\documentclass[reqno,twoside,11pt]{amsart}

\usepackage[T1]{fontenc}
\usepackage[english]{babel}
\usepackage{lmodern}
\usepackage{bbm}
\usepackage{amsmath,amssymb,amsthm,mathtools,mathrsfs}
\usepackage{microtype}
\usepackage{setspace}
\usepackage[margin=1in]{geometry}
\usepackage{paralist}
\usepackage[all]{xy}
\usepackage{xcolor}
\usepackage{tikz-cd}

\usepackage[colorlinks,citecolor=magenta,pagebackref=true,urlcolor=magenta,bookmarksdepth=3]{hyperref}

\theoremstyle{plain}
\newtheorem{theorem}{Theorem}[section]
\newtheorem{thm}[theorem]{Theorem}
\newtheorem{corollary}[theorem]{Corollary}
\newtheorem{lemma}[theorem]{Lemma}
\newtheorem{prop}[theorem]{Proposition}

\newtheorem{claim}[theorem]{Claim}

\theoremstyle{definition}
\newtheorem{definition}[theorem]{Definition}
\newtheorem{example}[theorem]{Example}
\newtheorem{remark}[theorem]{Remark}
\newtheorem{question}[theorem]{Question}

\newcommand{\F}{\mathcal F}
\newcommand{\C}{\mathbb C}
\newcommand{\fldk}{\mathbbm{k}}
\newcommand{\fldK}{\mathbb K}
\newcommand{\m}{\mathfrak m}

\DeclareMathOperator{\Hom}{Hom}
\DeclareMathOperator{\Ext}{Ext}
\DeclareMathOperator{\Tr}{Tr}
\DeclareMathOperator{\Vol}{Vol}
\DeclareMathOperator{\vol}{vol}
\DeclareMathOperator{\contract}{contract}
\DeclareMathOperator{\HR}{HR}

\title[Parseval--Rayleigh theory]{Parseval--Rayleigh theory and Lefschetz properties of $F$-pure rings}
\author[Karim Adiprasito]{Karim Alexander Adiprasito}
\address{Karim Adiprasito, Ryoshun Oba, and Vasiliki Petrotou, Sorbonne Université and Université Paris Cité, CNRS, IMJ-PRG, F-75005 Paris, France}
\email{adiprasito@imj-prg.fr; oba@imj-prg.fr; petrotou@imj-prg.fr}
\author{Eric Katz}
\address{Eric Katz, Department of Mathematics, The Ohio State University, 231 West 18th Avenue, Columbus, OH 43210-1174}
\email{katz.60@osu.edu}

\author{Ryoshun Oba}

\author[Stavros Papadakis]{Stavros Argyrios Papadakis}
\address{{Stavros Papadakis}, Department of Mathematics, University of Ioannina, Ioannina, 45110, Greece}
\email{spapadak@uoi.gr}
\author[Vasiliki Petrotou]{Vasiliki Petrotou}



\begin{document}

\begin{abstract}
We prove that in characteristic $2$, generic Artinian reductions of positive-dimensional standard graded Gorenstein $F$-pure algebras have the Strong Lefschetz Property for every choice of positive parameter degrees. Contrary to a folklore conjecture, we construct over every field of positive characteristic $p$ a standard graded complete intersection domain whose generic linear Artinian reduction fails to have the Weak Lefschetz Property. Our positive result holds under a hypothesis strictly weaker than $F$-purity which we call $F$-wideness. Using the Parseval--Rayleigh identity for the socle volume map, we characterize $F$-wideness in terms of $p$-anisotropy. We give applications, which include the Strong Lefschetz Property for generic Pfaffian rings, determinantal rings of generic square matrices and standard graded Gorenstein section rings of $F$-split varieties.

\,

\,

\,

\end{abstract}

\maketitle

\section{Introduction}
\subsection{Generic Lefschetz theorems in commutative algebra}

Geometric ideas often inspire algebra. The Hard Lefschetz Property of the cohomology ring
\[H^*(X,\mathbb C)=\bigoplus_{i\geq 0} H^i(X,\mathbb C)\]
of an $s$-dimensional smooth complex projective variety $X$ is one such idea. Here, $H^*(X,\C)$ is a graded-commutative  algebra. A Lefschetz class is an element $\ell\in H^2(X,\C)$ such that for all $0\leq i\leq s$, multiplication by $\ell^{s-i}$ induces an isomorphism $H^{i}(X,\C)\cong H^{2s-i}(X,\C)$. One can define a commutative ring by considering the even-degree elements of $H^*(X,\C)$, i.e., by setting $A_i\coloneqq H^{2i}(X,\C)$. The Hard Lefschetz Property then gives isomorphisms $\times \ell^{s-2i} \colon A_i\to A_{s-i}$  for all $0\leq 2i\leq s$. This motivates the {\em Strong Lefschetz Property} as a natural condition to consider for graded Artinian $\fldk$-algebras for some field $\fldk$. Moreover, given a  $d$-dimensional standard graded Gorenstein $\fldk$-algebra $S$, one can consider its Artinian reduction
\[\mathcal{A}\coloneqq S/(\theta_1,\dots,\theta_d)\]
where $\theta_1,\dots,\theta_d$ is a homogeneous linear system of parameters. Suppose that $\mathcal{A}=\bigoplus_{i=0}^{s} \mathcal{A}_i$ is a graded algebra with $\mathcal{A}_s\neq 0$. We say that $\ell\in\mathcal{A}_1$ is a \emph{weak Lefschetz element} if multiplication
\[
    \times\ell:\mathcal{A}_i\longrightarrow \mathcal{A}_{i+1}
\]
has full rank for all $0\leq i\leq s-1$. It is a \emph{strong Lefschetz element} if every map
\[
    \times\ell^q:\mathcal{A}_i\longrightarrow \mathcal{A}_{i+q}
\]
has full rank for all $0\leq i \leq s-1$ and $1\leq q \leq s-i$.

The algebra $\mathcal{A}$  has the Weak Lefschetz Property (WLP), respectively, the Strong Lefschetz Property (SLP), if such an element exists. A good reference for both properties is the book  \cite{Hetal}.

The Weak Lefschetz Property is relevant in view of its implications for Hilbert functions. Recall that a sequence of integers
$a_0, a_1, \dots, a_s$ is \emph{unimodal} if there exists an index $k$ such
that
\[
  a_0 \le a_1 \le \cdots \le a_k \ge a_{k+1} \ge \cdots \ge a_s.
\]

The Hilbert function $i \mapsto \dim_\Bbbk \mathcal{A}_i$ of $\mathcal{A}$
is the coefficient sequence of the numerator of the Hilbert series of $S$. 
More precisely, its Hilbert series can be written as
\[
\operatorname{Hilb}(S,t)=\frac{h_0+h_1t+\cdots+h_st^s}{(1-t)^d}.
\]
The sequence $(h_0,h_1,\ldots, h_s)$ is called the $h$-vector of $S$. Since $S$ is Cohen–Macaulay of dimension~$d$, all $h_i$ are nonnegative integers and the $h$-vector is independent of the choice of the homogeneous linear system of parameters $\theta_1,\dots,\theta_d$. 
Under the Gorenstein  assumption on $S$, this sequence is symmetric, and if  $\mathcal{A}$ moreover has the
WLP, it is also unimodal.

If $\ell$ and $\theta_1,\dots,\theta_d$ are allowed to vary in some parameter space, the condition that $\ell$ is a strong Lefschetz element for an Artinian reduction is Zariski open. Thus, it makes sense to look for the most general choice of $\ell$ and $\theta_1,\dots,\theta_d$.  Searching for this leads us to the notion of {\em generic Lefschetz element in a generic Artinian reduction} where the coefficients of a system of parameters $\theta_1,\ldots,\theta_d$ and of the generic Lefschetz element $\ell$ are chosen to be algebraically independent over the ground field.
For a positive-dimensional Cohen--Macaulay algebra $S$, we say that $S$ satisfies the SLP (resp., WLP) if the property holds for its generic linear Artinian reduction. For further details on generic Artinian reductions, we refer the reader to  Subsection \ref{subsec!genericartinianreduction}.

We can now ask the following question.
\begin{question} \label{q:lefschetz}
For any positive-dimensional reduced standard graded Gorenstein $k$-algebra, does the SLP (respectively, WLP) hold for the generic linear form on the generic linear Artinian reduction?
\end{question}

Our result gives a negative answer to the above question for integral domains in every positive characteristic:

\begin{thm}\label{thm:intro_counterexample}
For every prime $p$ and every field $\fldk$ of characteristic $p$, there exists a standard graded complete intersection $\fldk$-algebra which is an integral domain and every linear Artinian reduction fails to have the WLP.
\end{thm}

The construction is given in Section~\ref{sec:domains_without_WLP}. Recently,  Hibi and Miyashita \cite{HibiMiyashita2026sec} answered Question~\ref{q:lefschetz} in the negative in the characteristic $0$ case by constructing standard graded Gorenstein domains over $\mathbb{Q}$ with non-unimodal $h$-vectors.

Stanley's broader conjectural picture asks for unimodality of the $h$-vectors of standard graded Cohen--Macaulay domains; see \cite{Braununimodal}. In this direction, Ferroni \cite{Fer2026}  constructed, in any characteristic, a standard graded Cohen-Macaulay integral domain whose Hilbert function
of its generic linear Artinian reduction is not unimodal.

In positive characteristic, the Frobenius
endomorphism provides a natural tool for approaching this question. In this
paper, we exploit it in characteristic~$2$, where the Strong Lefschetz
Property is obtained from a stronger property, called anisotropy, which we
establish through the Parseval--Rayleigh identities. We then study which
hypotheses, such as $F$-purity, allow this approach to be carried over to
other Gorenstein algebras. We remark that a recent preprint by Adiprasito \cite{Adiprasito} demonstrates that
passing through anisotropy to show SLP could fail in characteristic $0$.

\subsection{Positive results}
 We approach Question~\ref{q:lefschetz} in characteristic~$2$ using the Frobenius
homomorphism. Indeed, our main condition is formulated in terms of  a new notion, which we call $F$-wideness and which is related to the Frobenius homomorphism.

\begin{thm}\label{thm:intro_Fpure_SLP}
Assume $\fldk$ is a characteristic $2$  field and $S$  is a positive-dimensional standard graded Gorenstein
$\fldk$-algebra which is $F$-wide
with respect to a positive degree sequence. Then the generic Artinian reduction  of $S$ with respect to
the same degree sequence satisfies the SLP.
\end{thm}

The condition of $F$-wideness is strictly weaker than $F$-purity, as discussed in Subsection~\ref{subs!comparisonFwideFpure}. Under suitable flatness conditions, the characteristic $2$ SLP implies the same condition in characteristic $0$ as per Remark \ref{rem:reduction_to_characteristic_zero}.

The strong Lefschetz result follows from an anisotropy condition in characteristic $2$: if $\mathcal{A}$ is a generic Artinian reduction of $S$ and $s$ is its socle degree, then 
\[
\alpha^2\ell^{s-2i}\neq 0
\]
for every nonzero $\alpha\in \mathcal{A}_i$ and every $0\le i\le \lfloor \frac{s}{2}\rfloor$, where $\ell$ is the generic linear form. 

We establish this property using the volume map, defined in Section  \ref{sec:volume}, which abstracts the degree map in cohomology. Let $R=\fldk[x_1,\dots,x_n]$ be a polynomial ring over $\fldk$,  $I$ a homogeneous ideal of $R$, and $S = R/I$. We prove  that $\vol(\alpha^2\ell^{s-2i})\neq0$ by relying on the Parseval–Rayleigh identity (\ref{eq:Parseval_Artinian_reduction})
 contained in Subsection \ref{subsec:expansion}:
\[\vol(\pi(w))
 =\sum_{u\in\mathcal M_s}
 \bigl(x_1^{p-1}\cdots x_n^{p-1}u^p
 \circ f_{I^{[p]}/I}\theta_1^{p-1}\cdots\theta_d^{p-1}w\bigr)
 \vol(\pi(u))^p.
\]
For $w=\alpha^2\ell^{s-2i}$, we show that the right-hand side is nonzero by studying the term $f_{I^{[p]}/I}$ which we call the {\em Fedder polynomial}; see Subsection \ref{subsec!3.1}. This polynomial reflects the action of Frobenius on $R/I$ or more accurately, the image of the Frobenius root of the colon ideal 
\[(I^{[p]}:I)^{[1/p]}\subset R\]
 under the projection $R\to R/I$.
The relevant nondegeneracy property for $f_{I^{[p]}/I}$ is  $F$-wideness, an intrinsic property of $R/I$ for a fixed degree sequence,  introduced in Definition~\ref{def:Fwide}. In Theorem~\ref{thm:Fwide_equiv}, we prove that it is equivalent, over an arbitrary ground field of characteristic $p$, to an anisotropy condition on the generic Artinian reduction, which we call $p$-AN. In characteristic $2$, this equivalence, together with the proof of Corollary~\ref{cor:Fwide_SLP}, yields  \[F\text{-wide}\Rightarrow 2\text{-AN}\Rightarrow\mathrm{SLP},\]
thereby establishing Theorem \ref{thm:intro_Fpure_SLP}. Combining Theorem \ref{thm:intro_Fpure_SLP} with 
Proposition~\ref{prop!everyFpureisFwide}, we conclude that
\[F\text{-pure}\Rightarrow\mathrm{SLP}.\]

In characteristic $p>2$, $F$-wideness implies a weaker $p$-anisotropy condition introduced by Karu--Larson--Stapledon \cite{KLS}:  
\[\alpha^p\ell^{s-pi}\neq0
    \qquad
    \text{for every }0\neq\alpha\in\mathcal A_i
    \text{ and every }i\leq\left\lfloor\frac{s}{p}\right\rfloor\]
This condition, however, is not enough to imply the Strong Lefschetz Property.

\subsection{Consequences for standard \texorpdfstring{$F$}{F}-pure families}\label{subsec:Fpure_examples}

Theorem~\ref{thm:intro_Fpure_SLP} implies the Strong Lefschetz Property for the following families, which we discuss individually in Section~\ref{sec:Fpure_applications}: $F$-pure complete intersections; generic Pfaffian rings; various generic square determinantal rings listed in Table \ref{tab:matrix_families}; Gorenstein normal affine semigroup rings; certain seminormal monoid and toric face rings; and normally generated graded Cohen--Macaulay section rings $S(X,\mathcal{L})$ of $F$-split
projective Cohen--Macaulay schemes $X$  with $\omega_X \cong \mathcal{L}^{\otimes a}$ for some
$a \in \mathbb{Z}$.

\subsection{Outline}

In Section \ref{sec:volume}, we describe the volume map of a Cohen--Macaulay ring in terms of traces, eventually specializing to Gorenstein rings. Sections \ref{sec:parsevalraeyleigh} and \ref{sec:differential} establish the polynomial and differential Parseval--Rayleigh identities, respectively. The Fedder root ideal is introduced in Section~\ref{sec:fedderrootideals}. We discuss and compare $F$-purity and $F$-wideness in Section \ref{sec!FpureFwide}. Section \ref{sec:anisotropy} deduces $p$-anisotropy and its Lefschetz Property consequences from $F$-wideness. Applications to $F$-pure rings are discussed in Section \ref{sec:Fpure_applications}. In Section \ref{sec:domains_without_WLP}, we give examples of  Gorenstein domains whose generic linear Artinian reduction does not have the Weak Lefschetz Property.

\,

\textbf{Acknowledgements} We thank Joel Hakavuori, who noticed the connection with $F$-purity in an earlier version of this paper. We also thank Patrick Brosnan, Mircea Musta\c{t}\u{a}, Claudiu Raicu, Frank-Olaf Schreyer, and Karen Smith for helpful discussions. We benefited from computations in Macaulay2 \cite{M2}, and thank its developers and contributors. K.\,A.\,A., R.\,O., and V.\,P. were supported by Horizon Europe ERC Grant 101045750 (HodgeGeoComb). R.\,O. was supported by JSPS Overseas Research Fellowships. Part of the results were conceived during the conference \emph{Combinatorics and Geometry in Mytilene}, supported by the ERC, the CNRS, and the municipalities of Mytilene and Western Lesbos.

\,

\textbf{AI Declaration}  This research was conducted independently by the authors. LLMs were used only at the final editing stage of the manuscript. All mathematical results, arguments, and proofs were developed and verified by the authors, who take full responsibility for the content of the work.

\section{Notation} \label{sec!notation}

Throughout the paper, $\fldk$ is a field and
\[
    R=\fldk[x_1,\ldots,x_n]
\]
is a standard graded polynomial ring, with $\deg x_i=1$ for all $1 \leq i \leq n$  
and graded maximal ideal $\m=(x_1,\ldots,x_n)$.

If $\fldK$ is a field extension of $\fldk$, we set 
\[
      R^{ \fldK}=\fldK[x_1,\ldots,x_n].
\]
More generally, for a $\fldk$-algebra $S$ we set $S^{ \fldK}= S \otimes_\fldk \fldK$.
For $s \geq 0$ we denote by  $\mathcal M_{s}$ the set of 
monic monomials of $R$ of degree $s$.

We often say that an ideal $I\subset R$ has a property when the quotient $R/I$ has that property.

For a graded module $N$, we write $N_i$ for its degree-$i$ component and use the convention
\[
    N(-a)_i=N_{i-a}.
\]

Given a homomorphism of rings $f\colon A\to B$, there is a free-module-preserving extension-of-scalars functor 
\[f^*\colon \operatorname{Mod}(A)\to \operatorname{Mod}(B)\]
given by $f^*M=M\otimes_A B.$

We will use the following well-known fact \cite[Theorem~2.79]{Hetal},  which we  call the  \emph{perfect Gorenstein pairing}. Assume
 ${\mathcal A} =\oplus_{i=0}^{s} {\mathcal A}_{i}$ 
 with ${\mathcal A}_{s} \not = 0$ is a standard graded Gorenstein
Artinian $\fldk$-algebra. Then ${\mathcal A}_{s}$ is $1$-dimensional, and 
for all $0 \leq i \leq s$ the multiplication map 
\[
{\mathcal A}_{i} \times {\mathcal A}_{s-i} \to {\mathcal A}_{s} \cong \fldk \] 
is a perfect pairing. In particular, 
\[ \dim_{\fldk} {\mathcal A}_{i} = 
  \dim_{\fldk} {\mathcal A}_{s-i}.
\]

For an ideal $J$ of a characteristic $p$ commutative ring $S$,   the {\em Frobenius p-th power} of $J$ is the ideal
\[
       J^{[p]}=(f^p\mid f\in J).
\]

\subsection{Generic Artinian reductions} \label{subsec!genericartinianreduction}
Let $I \subset R$ be a homogeneous ideal such that 
$R/I$ has Krull dimension $d \geq 1$. 
Let $t_1,\ldots,t_d$ be positive integers. Introduce algebraically independent variables
\[
    \theta_{i,u}
    \qquad
    (1\leq i\leq d,\ u\in\mathcal M_{t_i})
\]
and let 
\[
    \fldK=\fldk(\theta_{i,u}:1\leq i\leq d,\ u\in\mathcal M_{t_i})
\]
be the corresponding purely transcendental field extension.

In $R^{\fldK}$,   set
\[
    \theta_i=\sum_{u\in\mathcal M_{t_i}}\theta_{i,u}u.
\]
The quotient
\[
    \mathcal A=R^{\fldK}/(I,\theta_1,\ldots,\theta_d)
\]
is the \emph{generic Artinian reduction} of $R/I$ with degree sequence $(t_1,\ldots,t_d)$.

To make the Lefschetz element generic as well, adjoin the independent variables
$\theta_{d+1,u}$ for $u\in\mathcal M_1$ and enlarge $\fldK$ accordingly. Then
\[
    \ell=\sum_{u\in\mathcal M_1}\theta_{d+1,u}u
\]
is the \emph{generic linear form}. When $t_1=\cdots=t_d=1$, we call $\mathcal A$ the \emph{generic linear Artinian reduction} of $R/I$.

\section{Volume map} \label{sec:volume}
In this section, $\fldk$ is a field of arbitrary characteristic. Recall that 
$R=\fldk[x_1,\ldots,x_n]$ is a standard graded polynomial ring.  For a homogeneous Artinian ideal
$I$ of $R$, Definition~\ref{def:abst_vol} below gives the abstract volume map associated with $R/I$. When $R/I$ is Gorenstein,
Definition~\ref{def:volume map concrete} 
provides the concrete volume map associated with $R/I$, which is a
vector space 
isomorphism from the homogeneous top component  of $R/I$ to the field $\fldk$.

\subsection{The abstract volume map on the canonical module} 
Let $I\subset R$ be a homogeneous ideal such that $R/I$ is Cohen--Macaulay of dimension $d$. We define 
its canonical module by
\begin{align}\label{eq:def canonical module}
    \omega_{R/I}:=\Ext_R^{n-d}(R/I,R(-n)).
\end{align}
A good reference for its properties is \cite[Chapter~3]{BH}.

Let $I\subset J$ be homogeneous ideals such that $R/I$ and $R/J$ are Cohen--Macaulay of the same dimension $d$. Functoriality of $\Ext$ applied to the natural projection $R/I\twoheadrightarrow R/J$ gives a graded $R$-module homomorphism
\begin{align}\label{eq:trace map}
    \Tr_{I/J}\colon\omega_{R/J}\longrightarrow\omega_{R/I},
\end{align}
which we call the \emph{trace map}.

The trace map is injective. Indeed, the exact sequence
\[
0\longrightarrow J/I\longrightarrow R/I\longrightarrow R/J\longrightarrow0,
\]
the dimension-depth inequality, and the Depth Lemma (\cite[Proposition 1.2.9]{BH}) show that $J/I$ is either zero or a Cohen--Macaulay module of dimension $d$. The associated long exact $\Ext$ sequence contains
\[
\Ext_R^{n-d-1}(J/I,R(-n))
 \longrightarrow \Ext_R^{n-d}(R/J,R(-n))
 \longrightarrow \Ext_R^{n-d}(R/I,R(-n)).
\]
Since $J/I$ is zero or Cohen--Macaulay of dimension $d$, the left-hand term vanishes. Hence~\eqref{eq:trace map} is injective.

Suppose now that $I$ is Artinian. Graded local duality gives natural $\fldk$-linear isomorphisms
\begin{align*}
    (\omega_{R/I})_{-j}\cong\Hom_{\fldk}((R/I)_j,\fldk)
    \qquad (j\in\mathbb Z).
\end{align*}
In particular, $(\omega_{R/I})_0$ is one-dimensional. Thus, for homogeneous Artinian ideals $I\subset J$, the restriction of $\Tr_{I/J}$ to  $(\omega_{R/J})_0$ is an isomorphism.

\begin{definition}\label{def:abst_vol}
Let $I\subset R$ be a homogeneous Artinian ideal. The \emph{abstract volume map} of $R/I$ is the inverse of the degree zero trace map:
\[
    \Vol\colon
    (\omega_{R/I})_0\longrightarrow(\omega_{R/\m})_0,
    \qquad
    \Vol=(\Tr_{I/\m}|_{(\omega_{R/\m})_0})^{-1}.
\]
\end{definition}

\begin{remark}\label{rem:vol}
Let $F_\bullet$ and $G_\bullet$ be graded free resolutions of $R/I$ and $R/\m$, respectively, as $R$-modules. A lift $F_\bullet\to G_\bullet$ of $R/I\twoheadrightarrow R/\m$ induces, by contravariance,
\[
    \Hom_R(G_\bullet,R(-n))
       \longrightarrow
    \Hom_R(F_\bullet,R(-n)).
\]
On $n$-th cohomology this is the trace map
\[
    \omega_{R/\m}\longrightarrow\omega_{R/I}.
\]
Its degree zero restriction is an isomorphism, and the abstract volume map is its inverse.
\end{remark}

Let $(F_\bullet,\partial_\bullet)$ be a minimal graded free resolution of $R/I$. Then $F_i=0$ for $i>n-d$. The canonical module has the presentation
\[
\omega_{R/I}
 \cong
\operatorname{coker}\!\left[
\Hom_R(F_{n-d-1},R(-n))
 \xrightarrow{\partial_{n-d}^*}
\Hom_R(F_{n-d},R(-n))
\right].
\]

\subsection{The Gorenstein case}\label{subsec:concrete volume}
Assume that $I$ is homogeneous and Gorenstein, and put $d=\dim R/I$. Then, for a minimal graded free resolution, $(F_\bullet,\partial_\bullet)$  of $R/I$, the top module has rank one, and we can write
\[
    F_{n-d}\cong R(-n-a),
\]
where $a$ is the $a$-invariant of $R/I$ (see, for example,~\cite[Def.~3.6.13]{BH}). 
Fix a homogeneous generator $e$ of $F_{n-d}$, and let $e^\vee$ be the dual generator of $\Hom_R(F_{n-d},R(-n))$. We call $e$ a \emph{top generator} of the resolution. Thus
\[
    \deg e=n+a,
    \qquad
    \deg e^\vee=-a.
\]
Since $R/I$ is Gorenstein, $\omega_{R/I}\cong(R/I)(a)$, and therefore
\begin{align}\label{eq:rep_can_mod}
    \omega_{R/I}\cong Re^\vee/Ie^\vee.
\end{align}

We now describe trace maps in these coordinates. Let $I\subset J$ be homogeneous Gorenstein ideals with
\[
    \dim R/I=\dim R/J=d.
\]
Choose minimal graded free resolutions $F_\bullet^I,F_\bullet^J$ and homogeneous generators
\[
    F_{n-d}^I=Re_I,
    \qquad
    F_{n-d}^J=Re_J.
\]
Let $a_I,a_J$ be the corresponding $a$-invariants. If
\[
    \varphi_\bullet:F_\bullet^I\longrightarrow F_\bullet^J
\]
lifts $R/I\twoheadrightarrow R/J$, then its top component is multiplication by a homogeneous polynomial $f_{I/J}$:
\begin{align}\label{eq:varphi_n}
    \varphi_{n-d}:Re_I\longrightarrow Re_J,
    \qquad
    e_I\longmapsto f_{I/J}e_J.
\end{align}
Dualizing and passing to cohomology gives
\begin{equation}\label{eq:multiplication}
\begin{aligned}
\Tr_{I/J}:Re_J^\vee/Je_J^\vee
   &\longrightarrow Re_I^\vee/Ie_I^\vee,\\
e_J^\vee&\longmapsto f_{I/J}e_I^\vee.
\end{aligned}
\end{equation}

\begin{prop}\label{prop:rel_vol_polynomial}
The following properties hold:
\begin{itemize}
\item[(a)] $\deg f_{I/J}=a_I-a_J$ and $f_{I/J}\in (I:J)$;
\item[(b)] the class $f_{I/J}+I\in R/I$ is nonzero and, for the fixed top generators $e_I,e_J$, is independent of the choice of the lift $\varphi_\bullet$;
\item[(c)] $(I:J)/I$ is a cyclic graded $R$-module generated by $f_{I/J}+I$.
\end{itemize}
\end{prop}

\begin{proof}
Part (a) follows from degree preservation in~\eqref{eq:varphi_n}. The condition $f_{I/J}\in (I:J)$ is equivalent to the fact that multiplication by $f_{I/J}$ in~\eqref{eq:multiplication} descends to the indicated quotients.

For (b), any two lifts of the same map between free resolutions are chain-homotopic. They therefore induce the same map on $\Ext$, so the class of $f_{I/J}$ modulo $I$ is independent of the lift. It is nonzero because the trace map is injective.

For (c), there are graded isomorphisms
\begin{align}\label{eq:cyclic_1}
 (I:J)/I
 &\cong\Hom_R(R/J,R/I)
 \cong\Hom_{R/I}(R/J,R/I),
\end{align}
where the first sends $f+I$ to multiplication by $f$. Since $\omega_{R/I}\cong(R/I)(a_I)$,
\begin{align}\label{eq:cyclic_2}
\Hom_{R/I}(R/J,R/I)
 \cong
\Hom_{R/I}(R/J,\omega_{R/I})(-a_I).
\end{align}
By \cite[Theorem~3.3.7(b)]{BH},
\begin{align}\label{eq:cyclic_3}
    \omega_{R/J}\cong\Hom_{R/I}(R/J,\omega_{R/I}).
\end{align}
Combining~\eqref{eq:cyclic_1}--\eqref{eq:cyclic_3} with
$\omega_{R/J}\cong(R/J)(a_J)$ gives
\[
    (I:J)/I\cong(R/J)(a_J-a_I).
\]
The degree-$(a_I-a_J)$ component of the module on the right is $(R/J)_0\cong\fldk$. Since $f_{I/J}+I$ is a nonzero element in that degree, it generates the module.
\end{proof}

The class $f_{I/J}+I$ is called the \emph{relative volume class} of the pair $I\subset J$, relative to the chosen resolutions and top generators.

\begin{lemma}\label{lem:transitive}
Let $I_1\subset I_2\subset I_3$ be homogeneous Gorenstein ideals of the same dimension, and fix minimal resolutions and top generators for all three quotients. Then
\[
    f_{I_1/I_2}f_{I_2/I_3}+I_1
      =f_{I_1/I_3}+I_1.
\]
\end{lemma}

\begin{proof}
The composite of lifts for $R/I_1\twoheadrightarrow R/I_2$ and $R/I_2\twoheadrightarrow R/I_3$ is a lift of $R/I_1\twoheadrightarrow R/I_3$. Its top component is multiplication by $f_{I_1/I_2}f_{I_2/I_3}$. Proposition~\ref{prop:rel_vol_polynomial}(b) gives the result.
\end{proof}

Now let $I$ be Artinian Gorenstein, let $s$ be the socle degree of $R/I$, and use the Koszul resolution $K_\bullet=K_\bullet(x_1,\ldots,x_n)$ of $R/\m$, with its standard top generator. The relative volume class for $I\subset\m$ is called the \emph{volume class} of $R/I$ and is denoted
\[
    f_I+I\in(R/I)_s.
\]
Under~\eqref{eq:rep_can_mod}, the abstract volume map is characterized by
\[
    (f_I+I)e^\vee\longmapsto1.
\]

\begin{definition}\label{def:volume map concrete}
Let $I$ be homogeneous Artinian Gorenstein of socle degree $s$, and fix a minimal resolution together with a generator of its top free module. The associated \emph{volume map} is the unique isomorphism of $\fldk$-vector spaces
\[
    \vol:(R/I)_s\longrightarrow\fldk
\]
such that $\; \vol(f_I+I)=1$. 
\end{definition}

\begin{remark}\label{rem:volume_scaling}
The abstract volume map in Definition~\ref{def:abst_vol} is canonical. The concrete identification of $(\omega_{R/I})_0$ with $(R/I)_s$, and hence the normalized map $\vol$, depends on the chosen generator of the rank-one top free module. Changing that generator rescales the volume class and the volume map by inverse nonzero scalars. All identities below are understood with a fixed compatible choice.
\end{remark}

\section{The Parseval--Rayleigh identity} \label{sec:parsevalraeyleigh}

In this section, we establish the Parseval-Rayleigh identity in the Gorenstein setting. This identity will play a key role in the proof of Theorem \ref{thm:Fwide_equiv}. For related previous work and computations, see \cite{AOPP} and \cite{AKOPP}.

Throughout this section, $\fldk$ has characteristic $p>0$. Let
\[
    F_R:R\longrightarrow R,
    \qquad r\longmapsto r^p,
\]
be the Frobenius endomorphism. For an $R$-module $M$, write
\[
    \F(M):=(F_R)^{*}(M)
\]
for its Frobenius extension of scalars. A useful reference is ~\cite[Section~8.2]{BH}.
Since $R$ is regular, the map $F_R$ is flat by Kunz's theorem \cite{Kunz1969}; hence $\F$ is exact. 
If a graded free module is written as $\bigoplus_jR(-a_j)$, its Frobenius extension of scalars is graded as $\bigoplus_jR(-pa_j)$. For an ideal $I\subset R$, let $I^{[p]}$ denote the ideal generated by the $p$-th powers of elements of $I$.

Write
\[
    \contract\colon R\times R\longrightarrow\fldk
\]
for the bilinear form for which the monic monomial basis is orthonormal. 
For $q\geq0$, we will write $\contract_q:R_q\times R_q\rightarrow\fldk$ for the restriction.
We write $g\circ h$ for $\contract(g,h)$.

\subsection{Concrete form in the Gorenstein case} \label{subsec!3.1}

For a complex $(C_\bullet,\partial_\bullet)$ of graded free modules, its Frobenius extension of scalars is $(\F C_\bullet,\F\partial_\bullet)$; in matrices, every entry of a differential is replaced by its $p$-th power and every shift is multiplied by $p$.

\begin{lemma}\label{lem:Frobenius_twist}
If $(F_\bullet,\partial_\bullet)$ is a minimal graded free resolution of $R/I$, then $(\F F_\bullet,\F\partial_\bullet)$ is a minimal graded free resolution of $R/I^{[p]}$. In particular, if $R/I$ is Artinian Gorenstein of socle degree $s$, then $R/I^{[p]}$ is Artinian Gorenstein of socle degree
\[
    ps+(p-1)n.
\]
\end{lemma}

\begin{proof}
Exactness follows from flatness of Frobenius, and the zeroth homology is $R/I^{[p]}$. Since the entries of every differential of a minimal resolution lie in $\m$, the entries of every twisted differential lie in $\m^{[p]}\subset\m$, so the twisted resolution is minimal. If $F_n\cong R(-(n+s))$, then
\[
    \F F_n\cong R(-p(n+s)).
\]
Thus the $a$-invariant, equivalently the socle degree, of $R/I^{[p]}$ is $p(n+s)-n=ps+(p-1)n$.
\end{proof}

Let $I \subset R$ be  a homogeneous Gorenstein ideal
and fix a 
graded free minimal resolution 
 $F_\bullet$ of $R/I$ as $R$-module
with a top generator.  By Lemma~\ref{lem:Frobenius_twist},
$\F F_\bullet$ is a minimal graded free resolution 
of $R/I^{[p]}$ as $R$-module. We fix the corresponding 
top generator. 
The relative volume class, with respect to the choices
of $F_\bullet, \F F_\bullet$ and the two top generators, 
for the projection
\[
    R/I^{[p]}\longrightarrow R/I
\]
will be called the \emph{Fedder class}; 
a homogeneous representative is denoted by $f_{I^{[p]}/I}$ 
and called a \emph{Fedder polynomial}.

From now on we also assume that  $I$ is an Artinian 
ideal of $R$. We denote by
\[
    \vol\colon (R/I)_s\longrightarrow\fldk
\]
the associated volume map to the pair 
($F_\bullet$, top generator) and by $s$ the socle
degree of $R/I$.

\begin{theorem}[Parseval--Rayleigh identity]\label{thm:Parseval}
For every $w\in R_s$ we have the following equality:
\begin{align}\label{eq:Parseval}
\vol(\pi(w))
 =\sum_{u\in\mathcal M_s}
 \bigl(x_1^{p-1}\cdots x_n^{p-1}u^p\circ f_{I^{[p]}/I}w\bigr)
 \vol(\pi(u))^p,
\end{align}
where $\pi:R\twoheadrightarrow R/I$ is the quotient map.
\end{theorem}

A similar identity was also proven by Pochekai in \cite{Pochekai2026}. A more general Parseval--Rayleigh identity in the Cohen-Macaulay setting was explored in the preprint \cite{AKOPP} and will be addressed in future work.

\begin{remark} 
The two polynomials paired in~\eqref{eq:Parseval} under contraction have the same degree. Indeed, combining Proposition~\ref{prop:rel_vol_polynomial} and Lemma~\ref{lem:Frobenius_twist} we have
\[
\deg f_{I[p]/I}=(p-1)(n+s).
\]
By Lemma~\ref{lem:vanish} below, the right-hand side in~\eqref{eq:Parseval}  is independent of the choice of representative of the Fedder class.
\end{remark}

We use three elementary lemmas.

\begin{lemma}\label{lem:factor_out}
Let $g,h\in R$ be homogeneous and assume
\[
    \deg(g^ph)=ps+(p-1)n.
\]

Then
\begin{align}\label{eq:factor_out}
&\sum_{u\in\mathcal M_s}
 \bigl(x_1^{p-1}\cdots x_n^{p-1}u^p\circ g^ph\bigr)
 \vol(\pi(u))^p \\
&\hspace{3em}=
\sum_{z\in\mathcal M_{s-\deg g}}
 \bigl(x_1^{p-1}\cdots x_n^{p-1}z^p\circ h\bigr)
 \vol(\pi(gz))^p.
\end{align}
Here $\mathcal M_i=\varnothing$ for $i<0$ and we use the convention that a sum over an empty indexing set is $0$.

\end{lemma}

\begin{proof}  
Both sides are $\fldk$-linear in $h$ and Frobenius-semilinear in $g$, so it is enough to take $g$ and $h$ to be monomials. If some exponent of $h$ is not congruent to $p-1$ modulo $p$, both sides vanish. Otherwise
\[
    h=x_1^{p-1}\cdots x_n^{p-1}v^p
\]
for a unique monomial $v$ of degree $s-\deg g$, and both sides equal $\vol(\pi(gv))^p$.
\end{proof}

\begin{lemma}\label{lem:vanish}
If $q\in I^{[p]}$ is homogeneous of degree $ps+(p-1)n$, then
\[
\sum_{u\in\mathcal M_s}
 \bigl(x_1^{p-1}\cdots x_n^{p-1}u^p\circ q\bigr)
 \vol(\pi(u))^p=0.
\]
\end{lemma}

\begin{proof}
It is enough to consider $q=g^ph$ with $g\in I$ homogeneous. Lemma~\ref{lem:factor_out} rewrites the displayed sum as

\[
\sum_{z\in\mathcal M_{s-\deg g}}
 \bigl(x_1^{p-1}\cdots x_n^{p-1}z^p\circ h\bigr)
 \vol(\pi(gz))^p,
\]
which is zero because $gz\in I_s$ whenever the indexing set is nonempty.
\end{proof}

\begin{lemma}\label{lem:ideal_membership}
Let $f_I$ represent the volume class of $R/I$ with respect to the pair 
($F_\bullet$, top generator). Then
\[
    f_{I^{[p]}/I}f_I
      -x_1^{p-1}\cdots x_n^{p-1}f_I^p
      \in I^{[p]}.
\]
\end{lemma}

\begin{proof}
We consider the chains of ideals $I^{[p]}\subseteq I\subseteq \m$ and $I^{[p]}\subseteq \m^{[p]} \subseteq \m$. The Lemma will follow as a consequence of Lemma~\ref{lem:transitive} once we verify $f_{\m^{[p]}/\m}=x_1^{p-1}\cdots x_n^{p-1}$.
Let $K_\bullet=K_\bullet(x_1,\ldots,x_n)$ be the Koszul complex. Choose a lift
\[
    \varphi_\bullet:F_\bullet\longrightarrow K_\bullet
\]
of $R/I\twoheadrightarrow R/\m$ whose top component represents $f_I$, and a lift
\[
    \psi_\bullet:\F F_\bullet\longrightarrow F_\bullet
\]
of $R/I^{[p]}\twoheadrightarrow R/I$ whose top component represents $f_{I^{[p]}/I}$. The Frobenius twist $\F\varphi_\bullet$ lifts
$R/I^{[p]}\twoheadrightarrow R/\m^{[p]}$.

Let
\[
    D\colon R^n\longrightarrow R^n,
    \qquad e_i^F\longmapsto x_i^{p-1}e_i
\]
where $e_i^F$ and $e_i$ are the standard generators of the two instances of $R^n$.
The induced Koszul map
\[
    \bigwedge^\bullet D\colon
    K_\bullet(x_1^p,\ldots,x_n^p)\longrightarrow K_\bullet(x_1,\ldots,x_n)
\]
lifts $R/\m^{[p]}\twoheadrightarrow R/\m$, and its top component is multiplication by
$x_1^{p-1}\cdots x_n^{p-1}$.
\end{proof}

\begin{proof}[Proof of Theorem~\ref{thm:Parseval}]
Both sides of~\eqref{eq:Parseval} are $\fldk$-linear in $w$. Since $(R/I)_s$ is one-dimensional and generated by $f_I+I$, it is enough to consider $w\in I_s$ and $w=f_I$.

If $w\in I_s$, then $f_{I^{[p]}/I}w\in I^{[p]}$ because
$f_{I^{[p]}/I}\in (I^{[p]}:I)$. The left-hand side is zero, and the right-hand side vanishes by Lemma~\ref{lem:vanish}.

For $w=f_I$, the left-hand side is $1$. By Lemmas~\ref{lem:ideal_membership} and~\ref{lem:vanish}, the right-hand side equals 
\[
\sum_{u\in\mathcal M_s}
 \bigl(x_1^{p-1}\cdots x_n^{p-1}u^p
 \circ x_1^{p-1}\cdots x_n^{p-1}f_I^p\bigr)
 \vol(\pi(u))^p.
\]
Lemma~\ref{lem:factor_out}, with $g=f_I$ and
$h=x_1^{p-1}\cdots x_n^{p-1}$, identifies this with
\[
    \bigl(x_1^{p-1}\cdots x_n^{p-1}
      \circ x_1^{p-1}\cdots x_n^{p-1}\bigr)
      \vol(\pi(f_I))^p=1. \qedhere
\]
\end{proof}

\subsection{Parseval--Rayleigh identity for an Artinian reduction}\label{subsec:expansion}

 Let $F_\bullet$ be a minimal graded free resolution over $R$ of a $d$-dimensional Gorenstein ring $R/I$, and write
\[
    F_{n-d}\cong R(-(n+a)),
\]
where $a$ is the $a$-invariant of $R/I$. Let
\[
    \Theta=(\theta_1,\ldots,\theta_d)
\]
be a sequence of homogeneous  elements in $R$ that descend to a   system of parameters for $R/I$, with $t_i=\deg\theta_i$, and put
\[
    T=t_1+\cdots+t_d.
\]
Since $R/I$ is Cohen--Macaulay, $\Theta$ is a regular sequence in $R/I$.

  Since $K_\bullet(\theta_1, \dots, \theta_d)$ is a bounded complex of free $R$-modules, the complex
\[
  F^{\Theta}_\bullet := F_\bullet \otimes_R K_\bullet(\theta_1, \dots, \theta_d)
\]
is quasi-isomorphic to the Koszul complex $K_\bullet(\theta_1, \dots, \theta_d; R/I)$, which is
acyclic with $H_0 = \mathcal{A}$ because $\Theta$ is a regular sequence in $R/I$. Hence $F^{\Theta}_\bullet$
is a graded minimal free resolution of $\mathcal{A} = R/(I + (\Theta))$ over $R$.

Hence
\[
    F_\bullet^\Theta
      \coloneqq F_\bullet\otimes_R K_\bullet(\theta_1,\ldots,\theta_d)
\]
is a minimal graded free resolution of $\mathcal A=R/(I+(\Theta))$ 
over $R$.
The algebra $\mathcal A$ is Artinian Gorenstein of socle degree $s=a+T$.

Let $e\in F_{n-d}$ be a top generator of $F_\bullet$. Then $e\otimes (e_1\wedge\dots\wedge e_d)$ is a  top generator of $F_\bullet^\Theta$. Let
\[
    \vol:\mathcal A_s\longrightarrow\fldk
\]
be the associated volume map.

The Frobenius twist of $F_\bullet^\Theta$ is
\[
    \F F_\bullet\otimes_R K_\bullet(\theta_1^p,\ldots,\theta_d^p).
\]
A chain map $\F F_\bullet^\Theta \to F_\bullet^\Theta$ is obtained by tensoring together the chain maps
$\F F_\bullet\to F_\bullet$ and $K_\bullet(\theta_1^p,\ldots,\theta_d^p)\to K_\bullet(\theta_1,\ldots,\theta_d)$. Consequently, 
a Fedder polynomial for $\mathcal A$ is
\[
    f_{I^{[p]}/I}\theta_1^{p-1}\cdots\theta_d^{p-1}.
\]
Theorem~\ref{thm:Parseval} therefore gives, for every $w\in R_s$,
\begin{align}\label{eq:Parseval_Artinian_reduction}
\vol(\pi(w))
 =\sum_{u\in\mathcal M_s}
 \bigl(x_1^{p-1}\cdots x_n^{p-1}u^p
 \circ f_{I^{[p]}/I}\theta_1^{p-1}\cdots\theta_d^{p-1}w\bigr)
 \vol(\pi(u))^p,
\end{align}
where $\pi:R\twoheadrightarrow\mathcal A$ is the quotient map.

\begin{remark} We refer the reader to \cite[Definition~3.1]{APP2} for  an alternative treatment of the volume map in the generic Artinian reduction case based on the notion of the generic polynomial reduction.
\end{remark}

\section{The differential identity}\label{sec:differential}

Let $R/I$ be a $d$-dimensional standard graded Gorenstein algebra over an arbitrary (not necessarily perfect) field 
 $\fldk$ of characteristic $p>0$, with $d>0$. Let $\mathcal A$ be
its generic Artinian reduction with parameter degrees $t_1,\ldots,t_d$,
socle degree $s$, and generic linear form $\ell$, as defined in
Subsection~\ref{subsec!genericartinianreduction}. Put $T=\sum_{i=1}^d t_i$
and $t_{d+1}=1$. The derivations with respect to the coefficients of the
parameters and of $\ell$ vanish on the subfield
\[
    \fldK_0=\fldk(\theta_{i,u}^p:1\le i\le d+1,\ u\in\mathcal M_{t_i})
    \subset\fldK.
\]
Fix a Fedder polynomial $f_{I^{[p]}/I}\in R$ and consider the corresponding
volume map appearing in the Parseval-Rayleigh identity~\eqref{eq:Parseval_Artinian_reduction}. We study the  identity obtained by differentiating \eqref{eq:Parseval_Artinian_reduction} with respect to the coefficients of the parameters. It will play a crucial role in the proof of Theorem~\ref{thm:Fwide_equiv}. For related
differential identities, see \cite{PP,KX,KLS}.

\begin{prop}[Differential Parseval--Rayleigh identity]\label{prop:differential_identity}
Let $0\le r<p$, let $w\in\fldK_0[x_1,\ldots,x_n]_{s-r}$, and let
$y\in\mathcal M_{(p-1)T+r}$. 
For $1\leq i\leq d+1$ and a factorization of a monomial into a product of degree $t_i$ monomials,  $y_i=u_1\cdots u_k$, write 
\[\partial_{i,y_i}=\partial_{\theta_{i,u_1}}\cdots\ \partial_{\theta_{i,u_k}}.\]
Factor $y$ as  $y=\prod_{i=1}^{d+1} y_i$
where for $1\leq i\leq d$, $y_i$ is a product of $p-1$ monomials, each of degree $t_i$ and $y_{d+1}$ is a product of r monomials, each of degree $1$. Set 
$\partial_y=\prod_{i=1}^{d+1} \partial_{i,y_i}$.
The derivative 
$\partial_y\vol(\pi(\ell^r w))$ is independent of the factorizations, and we have 
\begin{equation}\label{eq:differential_identity}
\partial_y\vol(\pi(\ell^r w))
 =(-1)^d r!\sum_{u\in\mathcal M_s}
 \bigl(x_1^{p-1}\cdots x_n^{p-1}u^p
 \circ f_{I^{[p]}/I}yw\bigr)\vol(\pi(u))^p.
\end{equation}
\end{prop}

\begin{proof}
Apply the indicated derivatives to~\eqref{eq:Parseval_Artinian_reduction}. They annihilate the coefficients of
$f_{I^{[p]}/I}$ and $w$, as well as every $p$-th power $\vol(\pi(u))^p$.
Thus, for $1\leq i\leq d$, $\partial_{i,y_i}$ acts only on $\theta_i^{p-1}$.
Since $\partial_{\theta_{i,u}}\theta_i=u$, we have $\partial_{i,y_i}\theta_i^{p-1}=(p-1)!y_i$ for $1\leq i\leq d$ and  
$\partial_{d+1,y_{d+1}}\ell^r=r!y_{d+1}$. Multiplying and using
$(p-1)!=-1$ replaces $\ell^r\theta_1^{p-1}\cdots\theta_d^{p-1}$ by  $(-1)^d r!\,y$, which depends only on $y$.
\end{proof}

\begin{remark}\label{rem:differential_coefficients}
For a general $w$ with coefficients in $\fldK$, differentiating its
coefficients produces additional product-rule terms. In the proof of
Theorem~\ref{thm:Fwide_equiv} we use $w=\alpha^p w_0$ with $w_0$ a
monomial. Its coefficients lie in $\fldK_0$, as required.
\end{remark}

\section{Fedder root ideals} \label{sec:fedderrootideals}
Throughout this section, $\fldk$ is an arbitrary field (not necessarily perfect) of characteristic $p>0$. 
After recalling in Subsection~\ref{subs!coefficientideals}   
the notion of coefficient ideal and in
Subsection~\ref{subs!Frobeniusroots}   the notion of  Frobenius root 
of an ideal, we 
define in Subsection~\ref{subsec:Fedder_root_presentation}
the  Fedder root and intrinsic Fedder
root of an ideal. These notions will play an important role in the definition
of F-wideness in Section~\ref{sec!FpureFwide}.

\subsection{Coefficient ideals}
\label{subs!coefficientideals}

 Let  $S$ be a commutative ring,  $P$ a free  $S$-module, and $N\subset P$ a submodule. The \emph{coefficient ideal} of  $N$, $\operatorname{Coeff}_S(N\subseteq P)$  is the smallest ideal $J\subset S$  such that  
 \[N\subseteq JP.\]

\begin{lemma} \label{l:coefficientideal} The coefficient ideal $J$
of $N$ has the following equivalent characterizations:
\begin{enumerate}
\item \label{i:invariantdef} $J=\sum_{\eta \in \Hom_S(P,S)} \eta(N)$ 
\item \label{i:basisdef} Let $\{e_i\}_{i\in U}$ be an $S$-basis 
of $P$. For  $x\in N$ and $i\in U$, define $a_i(x) \in S$ by
\[x=\sum_{i\in U} a_i(x)e_i.\]
Then $J=(a_i(x)\mid x\in N, i\in U)$.
\end{enumerate}
\end{lemma}

\begin{proof}
 Call $J_1$ and $J_2$ the ideals defined in each item.
We first show that  $J_2$ is the minimal ideal $J$ satisfying $N\subset JP$. Clearly, $N\subset J_2P$, so $J\subset J_2$. 
Since $\{e_i\}_{i\in U}$ is a basis, 
for $x\in N$, $\sum_{i\in U} a_i(x)e_i\in JP$ implies $a_i(x)\in J$
for all $i\in U$. Hence $J_2\subset J$.

 Now, we prove the equivalence of \eqref{i:invariantdef} and \eqref{i:basisdef}. Write $e_i^\vee\in \Hom_S(P,S)$ for the element defined by $e_i^\vee(e_j)=\delta_{ij}$.  Then 
\[J_2=\sum_{i\in U} e_i^\vee(N)\subset J_1.\]
Let $\eta(x)\in J_1$ for $\eta\in \operatorname{Hom}_S(P,S)$ and $x\in N$. Then,
\[\eta(x)=\sum_{i\in U} a_i(x)\eta(e_i)\in J_2.\]
Hence, $J_1\subset J_2$.
\end{proof}

\subsection{Frobenius decompositions and Frobenius roots}
\label{subs!Frobeniusroots}
Recall that  $R=\fldk[x_1,\ldots,x_n]$ is a standard graded polynomial ring over a field 
  $\fldk$ of characteristic $p>0$.

\begin{definition}[Frobenius root]
The {\em Frobenius root} of an ideal $I\subseteq R$, denoted $I^{[1/p]}$, is the smallest ideal $J$ such that $I\subseteq J^{[p]}$, where
$J^{[p]}=(f^p\mid f\in J)$.
\end{definition}

We note that the Frobenius root of $I$ is equal to the coefficient ideal of the submodule $F_{R*}I\subseteq F_{R*}R$. For more background on Frobenius roots, see \cite{BMS}.
Unpacking the characterization in Lemma~\ref{l:coefficientideal}, we obtain the following description.
Write
\[
    \fldk^p=\{c^p:c\in\fldk\},
    \qquad
    R^p=\fldk^p \; [x_i^p :  1 \leq i \leq n].
\]
Choose a basis $\Lambda$ of $\fldk$ as a vector space over $\fldk^p$, and let
\[
    E=\{x_1^{a_1}\cdots x_n^{a_n}:0\leq a_i\leq p-1\}.
\]

Then $\Lambda E=\{\lambda e:\lambda\in\Lambda,\ e\in E\}$ is a basis of $R$ as an $R^p$-module.

Consequently, every $h\in R$ has a unique finite {\em Frobenius decomposition}
\begin{align}\label{eq:arbitrary_Frob_decomposition}
    h=\sum_{\lambda\in\Lambda}\sum_{e\in E}
       \lambda e\,h_{\lambda,e}^p,
    \qquad h_{\lambda,e}\in R
\end{align}
where we call the $h_{\lambda,e}$'s the {\em Frobenius coefficients}.
For an ideal $Q=(h_1,\ldots,h_r)\subset R$, 
the Frobenius root of $Q$ is equal to
\[
    Q^{[1/p]}
      =((h_{j})_{\lambda,e} \; : \; 1\leq j\leq r,\ \lambda\in\Lambda,\ e\in E).
\]
Note that
\begin{align*}
    (Q_1+Q_2)^{[1/p]}=Q_1^{[1/p]}+Q_2^{[1/p]},
    \qquad
    (I^{[p]})^{[1/p]}=I.
\end{align*}

\subsection{Fedder root ideals}
\label{subsec:Fedder_root_presentation}

We now define the notions of Fedder root ideal and intrinsic 
Fedder root ideal. Recall that  $R=\fldk[x_1,\ldots,x_n]$ is a standard graded polynomial ring over a field 
  $\fldk$ of characteristic $p>0$.
  We assume that $I$ is a homogeneous ideal of $R$, and we set $S=R/I$.

\begin{definition}[Fedder root ideal]~\label{defn!fedderroot}
The {\em Fedder root ideal}  of $I$ in $R$ is the ideal 
\begin{align*}
    \mathfrak J_F^R(I)
      =(I^{[p]}:I)^{[1/p]}
      \subset R.
\end{align*}
\end{definition}

Since $I^{[p]}\subset (I^{[p]}:I)$,
we have
\[
    I=(I^{[p]})^{[1/p]}
      \subset\mathfrak J_F^R(I).
\]

\begin{definition}[Intrinsic Fedder root ideal]~\label{defn!intrinsicfedderroot}
We define the {\em intrinsic Fedder root ideal} to be the ideal
\[
    \mathfrak J_F(I) = \pi\bigl(\mathfrak J_F^R(I)\bigr)\subset S,
\]
where $\pi : R \to S$ is the natural ring epimorphism
that sends $a$ to $a + I$.
\end{definition}

The intrinsic Fedder root ideal is independent of the presentation 
of $S$ as a quotient of a polynomial ring as it can be described as the trace of a module \cite[Section~2H]{Lam:lectures}. The following lemma will be used in the proof.

\begin{lemma} \label{l:traceformula} Let $R\to S$ be a homomorphism of commutative rings such that
$S$ is a finite free $R$-module and $\operatorname{Hom}_R(S,R)$
is a free $S$-module of rank one.

Let $I\subseteq R$ and $J\subseteq S$ be ideals satisfying
$IS\subseteq J$.
Then, for $\pi\colon R\to R/I$,
\[
\pi(\operatorname{Coeff}_R((IS:_S J)\subseteq S))
=
\sum_{\mu\in\operatorname{Hom}_{R/I}(S/J,R/I)}
\operatorname{Im}(\mu).
\]
\end{lemma}

\begin{proof}
Choose a generator $\tau$ of the free rank one
$S$-module $\operatorname{Hom}_R(S,R)$. For each $s\in S$,
define
\[
\tau_s:S\longrightarrow R,\qquad
t\longmapsto\tau(st).
\]
Every $R$-linear map $S\to R$ is of this form.

It is a straightforward verification that there is an isomorphism of $R/I$-modules
\[
(IS:_S J)/IS
\xrightarrow{\ \sim\ }
\operatorname{Hom}_{R/I}(S/J,R/I),
\]
given by
\[
s+IS\longmapsto
\bigl[t+J\longmapsto\pi\circ \tau_s(t)\bigr].
\]
Indeed, one notes that any homomorphism $S/J\to R/I$ is induced by some $\tau_s\colon S\to R$ satisfying $\tau_s(J)\subseteq I$. 
Now, 
\begin{multline*}
\pi\left(\operatorname{Coeff}_R((IS:_S J)\subseteq S)\right)
=\sum_{\eta \in \Hom_R(S,R)} \pi\circ\eta((IS:_S J))
=\bigg(\tau_s(x)\mid s\in S, x\in (IS:_S J)\bigg)\\
=\bigg(\tau_x(s)\mid s\in S, x\in (IS:_S J)\bigg)
= \sum_{x\in (IS:_S J)} \pi\circ\tau_x(S)
= \sum_{\mu\in \operatorname{Hom}_{R/I}(S/J,R/I)} \operatorname{Im}(\mu)\qedhere
\end{multline*}
\end{proof}

\begin{prop} \label{prop:Fedder_root_presentation_independent} The intrinsic Fedder root ideal is equal to the trace of the $S$-module $F_{S*}S$:
\[ \mathfrak J_F(I)=\sum_{\mu \in \Hom_S(F_{S*}S,S)} \operatorname{Im}(\mu).
\]
\end{prop}

\begin{proof}
  Let $L$ be the field obtained by adjoining the coefficients of a finite generating set of $I$ to  $\fldk^p$. Then, the first extension in  $\fldk^p\subseteq L\subseteq \fldk$ is finite. This generating set generates an ideal 
    \[H\subseteq T\coloneqq L[x_1,\dots,x_n]\]
     such that $I=HR$. 
     Since $T$ is an $R^p$-module, $F_{R*}T$ is an $R$-module. In fact, it is a finite free $R$-module with basis given
   by 
   \[\{w x^{\alpha}\mid  w\in W,\ \alpha \in \{0,1,\dots,p-1\}^n\}\]
   where $W$ is a basis of $L$ over $\fldk^p$.
 
Pick some $w_0\in W$. 
Define an $R$-module homomorphism 
\[\tau\colon F_{R*}T\to R,\quad \tau\colon \sum_{w,\alpha} r^p_{w,\alpha} wx^{\alpha} \mapsto r_{w_0,(p-1)\mathbf{1}}\]
where $(p-1)\mathbf{1}$ is the $n$-vector all of whose entries are $p-1$.
We claim that $\Hom_R(F_{R*}T,R)$ is a free rank one $F_{R*}T$-module generated by $\tau$. 
Indeed, define the $\fldk^p$-linear projection onto the $w_0$-component, 
\[\lambda:L\to \fldk^p,\quad \lambda\colon \sum_w c_w^p w\mapsto c_{w_0}^p.\]
Since $L$ is a field, the pairing
\[
L\times L\longrightarrow \fldk^p,\qquad
(a,b)\longmapsto\lambda(ab)
\]
is perfect. Let $\{w^\vee:w\in W\}$ be the
basis of $L$ over $\fldk^p$ dual to $W$ under this pairing. For $w,w'\in W$ and
$\alpha,\beta\in\{0,\ldots,p-1\}^n$, we have
\[
  \bigl(F_{R*}(w^\vee x^{(p-1)\mathbf{1}-\alpha})\cdot\tau\bigr)
  \bigl(F_{R*}(w'x^\beta)\bigr)
  = \delta_{w,w'}\,\delta_{\alpha,\beta},
\]
that is,
$\{F_{R*}(w^\vee x^{(p-1)\mathbf{1}-\alpha})\cdot \tau\}_{w,\alpha}$ is the free $R$-module basis of $\Hom_R(F_{R*}T,R)$ dual to 
$\{F_{R*}(wx^\alpha)\}_{w,\alpha}$. 
Since the elements $\{F_{R*}w^\vee x^{(p-1)\mathbf{1}-\alpha}\}_{w,\alpha}$
also form an $R$-basis of $F_{R*}T$,
the homomorphism of $T$-modules
\[
F_{R*}T\xrightarrow{\ \sim\ }
\operatorname{Hom}_R(F_{R*}T,R),
\qquad
F_{R*}t\longmapsto F_{R*}t\cdot\tau
\]
is an isomorphism. 
     
Now, take a basis $U$ of $\fldk$ over $L$. Set $D=(H^{[p]}:H)\subseteq T$, and write
    \[R=\bigoplus_{u\in U} uT,\quad I=\bigoplus_{u\in U} uH,\quad (I^{[p]}:I)=\bigoplus_{u\in U} uD\]
    where the last identification follows from $I^{[p]}=H^{[p]}R=\bigoplus_{u\in U} uH^{[p]}T$. Thus,
    \[S=R/I=\bigoplus_{u\in U} u(T/H),\quad F_{R*}S=\bigoplus_{u\in U} F_{R*}u(T/H) .\]

Since the pairs
$\left\{F_{R*}uD\subseteq F_{R*}uT\right\}$
are isomorphic for all $u\in U$, their coefficient ideals in $R$
coincide. 
Thus
\[\operatorname{Coeff}_R\bigl(
F_{R*}(I^{[p]}:I)\subseteq F_{R*}R
\bigr)=
\sum_{u\in U}
\operatorname{Coeff}_R\bigl(
F_{R*}(uD)\subseteq F_{R*}(uT)
\bigr)
=
\operatorname{Coeff}_R\bigl(
F_{R*}D\subseteq F_{R*}T
\bigr).
\]
Similarly, the $S$-modules $F_{R*}(u(T/H))$ are all isomorphic.
Since the trace ideal of a direct sum is the sum of
the trace ideals of its summands, we obtain
\[\sum_{\mu\in\operatorname{Hom}_S(
    F_{S*}S,S)}\operatorname{Im}(\mu)
 =\sum_{u\in U} \left(\sum_{\mu\in\operatorname{Hom}_S(
    F_{R*}u(T/H),S)}\operatorname{Im}(\mu)\right)
=\sum_{\mu\in\operatorname{Hom}_S(
    F_{R*}(T/H),S)}\operatorname{Im}(\mu).\]
Since $F(I)T=H^{[p]}$, by applying Lemma~\ref{l:traceformula}
 to the Frobenius homomorphism
$R\to T$, with the ideals $I\subseteq R$
and $H\subseteq T$, we obtain
\begin{multline*}
\mathfrak J_F(I)=\pi\bigl(\operatorname{Coeff}_R(
    F_{R*}(I^{[p]}:I)\subseteq F_{R*}R)\bigr)=\pi\bigl(\operatorname{Coeff}_R(
    F_{R*}D\subseteq F_{R*}T)\bigr)\\
=\sum_{\mu\in\operatorname{Hom}_S(
    F_{R*}(T/H),S)}\operatorname{Im}(\mu)
=\sum_{\mu\in\operatorname{Hom}_S(
    F_{S*}S,S)}\operatorname{Im}(\mu). \qedhere
\end{multline*}

  \end{proof}

Now assume that $I\subset R$ is homogeneous and Gorenstein, and fix a
Fedder polynomial $f_{I^{[p]}/I}$.  By
Proposition~\ref{prop:rel_vol_polynomial}(c),
\[
    (I^{[p]}:I)
      =
    I^{[p]}+(f_{I^{[p]}/I}).
\]
Hence 
\begin{align}\label{eq:Fedder_root_polynomial}
    \mathfrak J_F^R(I)
      =
    I+(f_{I^{[p]}/I})^{[1/p]}.
\end{align}
It is this description of the Fedder root ideal that we will use in the sequel.

\section{\texorpdfstring{$F$}{F}-pure and 
\texorpdfstring{$F$}{F}-wide properties}  \label{sec!FpureFwide}

In the present section, $R=\fldk[x_1,\ldots,x_n]$ denotes a standard graded polynomial ring over a field 
  $\fldk$ of characteristic $p>0$.  We do not assume that $\fldk$ is perfect.  In Subsection~\ref{subs!Fpurity}
we recall the definition and some properties of $F$-purity.
In Subsection~\ref{subs!Fwideness} we introduce the notion of
$F$-wideness. Finally, in Subsection~\ref{subs!comparisonFwideFpure}  
we compare $F$-purity and $F$-wideness.

\subsection{ \texorpdfstring{$F$}{F}-purity}   \label{subs!Fpurity}
A ring $S$ of characteristic $p$ is \emph{$F$-pure} if the Frobenius map 
$S\to F_*S, u \mapsto u^p$
is pure as a map of $S$-modules, i.e., for any $S$-module $Q$,
 $S\otimes_S Q\to F_*S\otimes_S Q$ is injective. We use the following graded form of Fedder's criterion \cite[Theorem~1.12]{Fedder1983}.

\begin{prop}[Fedder's criterion] \label{prop:Fedder_criterion}
Let $I\subset R$ be a homogeneous ideal. Then $R/I$ is $F$-pure if and only if
\[
    (I^{[p]}:I)\not\subset\m^{[p]}.
\]
\end{prop}

\begin{corollary}\label{cor:FpureGorensteincase}
Let $I\subset R$ be a homogeneous ideal. Then $R/I$ is $F$-pure if and only if
\[
    \mathfrak J_F^R(I)=R.
\]
\end{corollary}

\begin{proof}
A proper homogeneous ideal of $R$ is contained in $\m$, and its Frobenius power is contained in $\m^{[p]}$. Therefore
\[
(I^{[p]}:I)^{[1/p]}=R
\quad\Longleftrightarrow\quad
(I^{[p]}:I)\not\subset\m^{[p]}.
\]
The result follows from Proposition~\ref{prop:Fedder_criterion}.
\end{proof}

We now record the complete intersection case of Fedder's criterion.

\begin{prop}[Fedder's criterion for complete intersections]\label{prop:Fedder_complete_intersection}
Let $I=(f_1,\ldots,f_c)\subset R$ be generated by a homogeneous regular sequence, and put $g=f_1\cdots f_c$. Then
\begin{align}\label{eq:Fedder_colon_complete_intersection}
   (I^{[p]}:I)=I^{[p]}+(g^{p-1}).
\end{align}
Consequently, $R/I$ is $F$-pure if and only if
\[
    g^{p-1}\notin\m^{[p]}.
\]
In characteristic $2$, this is equivalent to the assertion that $g$ contains a squarefree monomial with nonzero coefficient.
\end{prop}

\begin{proof}
As in Lemma~\ref{lem:ideal_membership}, we define a chain map
  \[
     K_\bullet(f_1^p, \dots, f_c^p; R)
    \longrightarrow K_\bullet(f_1, \dots, f_c; R)
  \]
  by
  \[
    e^F_{i_1} \wedge \dots \wedge e^F_{i_k} \longmapsto
    (f_{i_1} \cdots f_{i_k})^{p-1}\, e_{i_1} \wedge \dots \wedge e_{i_k}
    \qquad (1 \le i_1 < \dots < i_k \le c),
  \]
  where $e^F_i$ and $e_i$ denote the standard generators of $K_1(f_1^p, \dots, f_c^p; R)$ and
  $K_1(f_1, \dots, f_c; R)$, respectively. It lifts
  $R/I^{[p]} \twoheadrightarrow R/I$, and its top component is multiplication by $g^{p-1}$. 
 
 Proposition~\ref{prop:rel_vol_polynomial}(c) gives~\eqref{eq:Fedder_colon_complete_intersection}. The second assertion follows from Fedder's criterion (Proposition~\ref{prop:Fedder_criterion}; see also \cite[Theorem~1.12]{Fedder1983} and~\cite{Fedder1987}). If $p=2$, then
\[
    \m^{[2]}=(x_1^2,\ldots,x_n^2),
\]
and a monomial does not belong to this ideal precisely when it is squarefree.
\end{proof}

\subsection{The definition of \texorpdfstring{$F$}{F}-wideness}  \label{subs!Fwideness}

In the present subsection we define the notion of $F$-wideness and prove
that in characteristic $2$ every homogeneous hypersurface is $F$-wide for the linear degree sequence. The main motivation for $F$-wideness 
comes from Theorem~\ref{thm:Fwide_equiv} and 
Corollary~\ref{cor:Fwide_SLP}.

\begin{definition}[\emph{$F$-wideness}] \label{def:Fwide}
Let $I \subset R$ be a homogeneous Gorenstein ideal. We denote by $d$ the Krull dimension of $R/I$ and assume $d \geq 1$. We fix positive integers $t_1,\ldots,t_d$. Let $\mathcal A$ be the generic Artinian reduction of $R/I$ with degree sequence $(t_1,\ldots,t_d)$, and let $s$ be its socle degree. Set
\[
    s_0=\left\lfloor\frac{s}{p}\right\rfloor,
    \qquad
    s'=s-s_0=
    \left\lceil\frac{(p-1)s}{p}\right\rceil.
\]
We say that $R/I$ is \emph{$F$-wide with respect to $(t_1,\ldots,t_d)$} if the image $\overline{\mathfrak J_F}$ of its Fedder root ideal in $\mathcal A$ satisfies
\[
    (\overline{\mathfrak J_F})_{s'}=\mathcal A_{s'}.
\]
\end{definition}

For the remainder of the subsection, assume $p=2$. Our next aim is to prove 
in Proposition~\ref{prop:Fwide_hypersurfacepart2}
that every homogeneous hypersurface is $F$-wide for the linear degree sequence.

Assume $n \ge 2$, and let $0 \neq f \in R$ be homogeneous of degree $q \ge 1$.
We set 
\[
   S=R/(f),  \quad \quad    J=(f)^{[1/2]},  \quad \quad   r=\operatorname{indeg}J,
\]
where $\operatorname{indeg} J$ is the minimum degree of a nonzero element of $J$.
We put  $d=\dim S=n-1$.
If $\mathcal A_{\mathbf t}$ is the generic Artinian reduction of $S$ with degree 
sequence $\mathbf t=(t_1,\ldots,t_d)$, then
\[
    s_{\mathbf t}=q-n+\sum_{i=1}^dt_i
\]
is its socle degree. 
For the linear degree sequence $\mathbf t= (1,1, \dots ,1)$ the socle degree 
of  $\mathcal A_{\mathbf t}$ is 
$q-1$. We set 
\[
   s=q-1,  \qquad    s_0=\left\lfloor\frac{s}{2}\right\rfloor,
    \qquad
    s' =s-s_0=\left\lceil\frac{s}{2}\right\rceil.
\]

\begin{prop}\label{prop:Fwide_hypersurfacepart1}
The following are equivalent:
\begin{itemize}
\item[(a)] $S$ is $F$-wide for the linear degree sequence;
\item[(b)] $\operatorname{indeg}J\leq s'$.
\end{itemize}
\end{prop}

\begin{proof}
Let $\theta_1,\ldots,\theta_d$ be the generic linear parameters and let $\fldK$ be their coefficient field. Since $d=n-1$,
\[
    R^{\fldK}/(\theta_1,\ldots,\theta_d)\cong\fldK[z].
\]

We denote by 
\[
   \mathcal A = R^{\fldK}/(f, \theta_1,\ldots,\theta_d)
\]
the generic linear Artinian reduction of $S$.
The image in $\fldK[z]$ (under the above isomorphism) of every nonzero homogeneous $h\in R_j$ is a nonzero scalar multiple of $z^j$: this is restriction to the generic line through the origin. Hence
\[
    \mathcal A\cong\fldK[z]/(z^q),
\]
so its socle degree is $q-1$. The image of $J$ in $\mathcal A$ is generated by $z^r$. It equals $\mathcal A$ 
in degree $s'$ if and only if $r\leq s'$, proving the equivalence.
\end{proof}

\begin{prop}
\label{prop:Fwide_hypersurfacepart2}
The ring $S$  is $F$-wide for the linear degree sequence.
\end{prop}

\begin{proof}
By the definition of $J$, $f\in J^{[2]}$. Since $f$ is homogeneous of degree $q$, this forces $2r\leq q$. Thus
\[
    r\leq\left\lfloor\frac q2\right\rfloor
      =\left\lceil\frac{q-1}{2}\right\rceil=s'.
\]
The result follows from Proposition~\ref{prop:Fwide_hypersurfacepart1}.
\end{proof}

\begin{remark}
  See Proposition~\ref{prop!nonFwideRemark} for examples of 
  algebras that are not $F$-wide for the 
  linear degree sequence.    
\end{remark}

\begin{remark}
With similar arguments one can show that Proposition \ref{prop:Fwide_hypersurfacepart2} holds in every positive characteristic.

\end{remark}

\subsection{Comparison of 
\texorpdfstring{$F$}{F}-pure 
and \texorpdfstring{$F$}{F}-wide properties}  \label{subs!comparisonFwideFpure}

Recall that $R=\fldk[x_1,\ldots,x_n]$ denotes a standard graded 
polynomial ring over a field 
  $\fldk$ of characteristic $p>0$.

\begin{prop} \label{prop!everyFpureisFwide}
Every standard graded Gorenstein $F$-pure algebra is $F$-wide for 
every degree sequence.     The converse is not true.
\end{prop}   

\begin{proof}  

Assume $S = R/I$ is F-pure, where $I \subset R$ is a homogeneous Gorenstein ideal with
  $\dim R/I \ge 1$. We get that $S$ is $F$-wide by combining 
Corollary~\ref{cor:FpureGorensteincase} with Definition~\ref{def:Fwide}.

In Examples~\ref{ex:Fwide_not_Fpure} and  \ref{ex:codim_two_Fwide_not_Fpure}
we give two examples of algebras that are $F$-wide with respect to
every degree sequence but are not $F$-pure.    
\end{proof}

\begin{example}[An $F$-wide integral domain which is 
not $F$-pure]\label{ex:Fwide_not_Fpure}
Let $\fldk=\mathbb F_2$, $R=\fldk[x,y,z]$, and
\[
    f=x^3+y^2z+yz^2,
    \qquad
    S=R/(f).
\]
We will prove that 
$S$
is a standard graded Gorenstein domain 
which is not
$F$-pure, but is $F$-wide with respect to every positive degree
sequence.

The Frobenius decomposition
\[
    f=x\cdot x^2+z\cdot y^2+y\cdot z^2
\]
gives
\[
    (f)^{[1/2]}=(x,y,z),
\]
which is also the Fedder root ideal in $R$ by~\eqref{eq:Fedder_root_polynomial}. For any positive degree sequence $(t_1,t_2)$, the generic reduction has socle degree $s=t_1+t_2$. The image of $(x,y,z)$ fills every positive degree, in particular degree $\lceil s/2\rceil$. Thus $S$ is $F$-wide for every such sequence by Definition~\ref{def:Fwide}.

On the other hand,
\[
    f\in(x^2,y^2,z^2)=\m^{[2]},
\]
so $S$ is not $F$-pure by Proposition~\ref{prop:Fedder_complete_intersection}. Finally,
\[
    \frac{\partial f}{\partial x}=x^2,
    \qquad
    \frac{\partial f}{\partial y}=z^2,
    \qquad
    \frac{\partial f}{\partial z}=y^2.
\]
These partial derivatives have no common projective zero. The plane cubic is therefore smooth, hence geometrically integral, and $S$ is a domain.
\end{example}

\begin{example}[A codimension $2$ $F$-wide integral 
domain which is not $F$-pure]
\label{ex:codim_two_Fwide_not_Fpure}
Assume that $\operatorname{char}\fldk=2$, let
\[
    R=\fldk[x,y,z,w],
    \qquad
    \m=(x,y,z,w),
\]
and set
\[
    f_1=z^2+yw,
    \qquad
    f_2=x^2+xw+yz,
    \qquad
    I=(f_1,f_2).
\]

We will prove that 
$S=R/I$
is a standard graded Gorenstein domain of codimension $2$
which is not
$F$-pure, but is $F$-wide with respect to every positive degree
sequence.

We first verify that $S$ is a domain.  The polynomial
\[
    f_1=z^2+yw
\]
is irreducible.  Indeed, regarding it as a polynomial in $z$ over
$\fldk(y,w)$, a factorization would imply that $yw$ is a square in
$\fldk(y,w)$, which is impossible, for example by the $y$-adic
valuation.  Hence
\[
    A_0:=\fldk[y,z,w]/(z^2+yw)
\]
is a domain.

Let $L=\operatorname{Frac}(A_0)$. 
We claim that the polynomial  $f_2$ is an irreducible element 
of the polynomial ring $L[x]$. We assume it is not and we will 
get a contradiction.  Since $\deg_x f_2 = 2$,
$f_2$ has  a root $\lambda \in L$.  Hence, 
\[
     \lambda^2 + \lambda w + y z = 0.
\]
In $L$, we  set 
$
    t=\frac zw
$
and  $v=\frac{\lambda}{w}$.  The relation $z^2=yw$ gives
\[
    z=tw,
    \qquad
    y=t^2w,
\]
and hence $L=\fldk(w,t)$.
Moreover,
\[
     v^2 + v + t^3 = 0.
\]
Therefore,  $v \in \fldk(w,t)$ is integral over the
integrally closed ring $\fldk(w)[t]$, hence $v \in \fldk(w)[t]$. 
We compare the degrees in $t$ of both sides in  
$v^2 + v = -t^3$.  
It is obvious that $v^2 + v$ is nonzero. This implies that
$\deg_t (v^2 + v)$ is even while $\deg_t t^3 = 3$, which is 
a contradiction.   Consequently, $f_2$ is an irreducible element 
of $L[x]$.

Since $f_2$ is monic as a polynomial in $x$, it follows that
\[
    A_0[x]/(f_2)
      \longrightarrow
    L[x]/(f_2)
\]
is injective.  The ring on the right is a field, so $S$ is a domain.
In particular, $f_1,f_2$ form a homogeneous regular sequence, and
$S$ is a codimension $2$ Gorenstein complete intersection.

Put $g=f_1f_2$.
A direct expansion gives
\[
\begin{aligned}
g
 &=x^2z^2+xwz^2+yz^3+x^2yw+xyw^2+y^2zw \\
 &=(xz)^2
   +(xw)z^2
   +(yz)z^2
   +(yw)x^2
   +(xy)w^2
   +(zw)y^2.
\end{aligned}
\]
Consequently, the Frobenius decomposition of $g$ gives
\[
    (g)^{[1/2]}
      =(xz,z,x,w,y)
      =\m.
\]
By Proposition~\ref{prop:Fedder_complete_intersection},
\[
    (I^{[2]}:I)=I^{[2]}+(g),
\]
and therefore
\[    \mathfrak J_F(I)
      =(I^{[2]}:I)^{[1/2]}                     
      =I+(g)^{[1/2]}                            
      =\m.
\]
Since $\m\neq R$, Corollary~\ref{cor:FpureGorensteincase} shows that $S$ is
not $F$-pure.

We now prove that $S$ is $F$-wide for every degree sequence.  Let $\mathbf t=(t_1,t_2)$
be any pair of positive integers, and let
\[
    \mathcal A_{\mathbf t}
      =S^{\fldK}/(\theta_1,\theta_2)
\]
be the generic Artinian reduction by parameters of degrees
$t_1,t_2$.  It is an Artinian complete intersection of type
$(2,2,t_1,t_2)$
in four variables.  Hence
\[
    \operatorname{Hilb}_{\mathcal A_{\mathbf t}}(\tau)
      =(1+\tau)^2
       (1+\tau+\cdots+\tau^{t_1-1})
       (1+\tau+\cdots+\tau^{t_2-1}),
\]
and its socle degree is
\[
    s=t_1+t_2.
\]
Thus
\[
    s'
      =\left\lceil\frac{s}{2}\right\rceil
      \geq1.
\]
The image of $\mathfrak J_F(I)=\m$ in
$\mathcal A_{\mathbf t}$ is the graded maximal ideal
$(\mathcal A_{\mathbf t})_+$.  Therefore
\[
    \bigl(\overline{\mathfrak J_F(I)}\bigr)_{s'}
      =(\mathcal A_{\mathbf t})_{s'}.
\]
Hence $S$ is $F$-wide with respect to every positive degree sequence.

We remark that Corollary~\ref{cor:Fwide_SLP} shows that every generic
Artinian reduction of $S$ has the Strong Lefschetz
Property.
\end{example}

\begin{remark}  
Continuing with Example~\ref{ex:codim_two_Fwide_not_Fpure},
we remark that there are (special) linear Artinian reductions of $S$
without the Strong Lefschetz Property.
Indeed, $y,w$ form a linear system of parameters,
since
\[
    S/(y,w)
      \cong
    \fldk[x,z]/(x^2,z^2)
\]
is a finite-dimensional $\fldk$-vector space.  
For every linear form
\[
    \ell=ax+bz
\]
in this quotient, one has
\[
    \ell^2=a^2x^2+b^2z^2=0,
\]
while
\[
    \bigl(\fldk[x,z]/(x^2,z^2)\bigr)_2
      =\fldk\cdot xz
      \neq0.
\]
Thus
\[
    \ell^2:
    \bigl(S/(y,w)\bigr)_0
      \longrightarrow
    \bigl(S/(y,w)\bigr)_2
\]
is never an isomorphism, and this special linear Artinian reduction
fails SLP.  

\end{remark}

\section{\texorpdfstring{$F$}{F}-wideness and anisotropy} \label{sec:anisotropy}

In the present section, $R=\fldk[x_1,\ldots,x_n]$ denotes a standard graded polynomial ring over a field 
  $\fldk$ of characteristic $p>0$. We do not assume that 
  $\fldk$ is perfect.
  In Subsection~\ref{subs!charofpanisotropy}
we prove the key Theorem~\ref{thm:Fwide_equiv} which relates $F$-wideness,
anisotropy of the Hodge-Riemann form and $p$-anisotropy. 
Finally, in Subsection~\ref{subs!lefschetzconsequences}
we discuss Lefschetz type consequences of $F$-wideness.

\subsection{Characterization by \texorpdfstring{$p$}{p}-anisotropy} \label{subs!charofpanisotropy}

Let $I\subset R$ be a homogeneous Gorenstein ideal
with Krull dimension of $R/I$ equal to $d > 0$.
Let $(\mathcal A,\ell)$ be its generic Artinian reduction and generic linear form for a degree sequence $(t_1,\ldots,t_d)$, and let $s$ be the socle degree of $\mathcal A$.
We set
\[
    s_0=\left\lfloor\frac{s}{p}\right\rfloor,
    \qquad
    s'=s-s_0.
\]

\begin{definition}[\emph{Symmetric $p$-linear Hodge--Riemann form}]
For $0\leq i\leq\lfloor s/p\rfloor$, we define the \emph{symmetric $p$-linear Hodge--Riemann 
form}  $\HR_{i,\ell}$ as follows:
\[
\HR_{i,\ell}:\mathcal A_i^p\longrightarrow\mathcal A_s\cong\fldK,
\qquad
(\alpha_1,\ldots,\alpha_p)
 \longmapsto
 \ell^{s-pi}\alpha_1\cdots\alpha_p.
\]
\end{definition}

\begin{definition}[\emph{$p$-anisotropy}]
We say that $(\mathcal A,\ell)$ satisfies \emph{$p$-anisotropy}, abbreviated \emph{$p$-AN}, if
\begin{align}\label{eq:pAN_definition}
    \alpha^p\ell^{s-pi}\neq0
    \qquad
    \text{for every }0\neq\alpha\in\mathcal A_i
    \text{ and every }i\leq\left\lfloor\frac{s}{p}\right\rfloor.
\end{align}
\end{definition}

Fix a Fedder polynomial $f=f_{I^{[p]}/I}$. With the basis $\Lambda E$ defined in Subsection~\ref{subs!Frobeniusroots}, write
\begin{align}\label{eq:Fedder_decomposition_general}
    f=\sum_{\lambda\in\Lambda}\sum_{e\in E}
       \lambda e\,f_{\lambda,e}^p.
\end{align}
Only finitely many terms are nonzero. Since $f$ is homogeneous, for fixed $e$ all nonzero $f_{\lambda,e}$ have the same degree; denote it by $d_e$. By~\eqref{eq:Fedder_root_polynomial},
\begin{align}\label{eq:Fedder_root_generators}
    \mathfrak J_F^R(I)=I+(f_{\lambda,e}:\lambda\in\Lambda,\ e\in E).
\end{align}

\begin{theorem}[Characterizations of $F$-wideness]
\label{thm:Fwide_equiv}
The following conditions are equivalent:
\begin{itemize}
\item[(a)] $R/I$ is $F$-wide with respect to
the degree sequence $(t_1,\ldots,t_d)$;

\item[(b)] the degree $s_0$ Hodge--Riemann form is anisotropic on
the diagonal; equivalently,
\begin{align}\label{eq:critical_degree_pAN}
    \alpha^p\ell^{s-ps_0}\neq0
    \qquad
    \text{for every }0\neq\alpha\in\mathcal A_{s_0};
\end{align}

\item[(c)] the pair $(\mathcal A,\ell)$ satisfies $p$-AN; that is,
\[
    \alpha^p\ell^{s-pi}\neq0
    \qquad
    \text{for every }0\neq\alpha\in\mathcal A_i
    \text{ and every }
    0\leq i\leq\left\lfloor\frac{s}{p}\right\rfloor.
\]
\end{itemize}
\end{theorem}

\begin{proof}
Clearly, \textnormal{(c)} implies \textnormal{(b)}.  We prove
\[
    \textnormal{(b)}
    \Longrightarrow
    \textnormal{(a)}
    \Longrightarrow
    \textnormal{(c)}.
\]

Let
\[
    T=t_1+\cdots+t_d
    \qquad\text{and}\qquad
    X=x_1^{p-1}\cdots x_n^{p-1}.
\]

We combine Equation~\eqref{eq:Parseval_Artinian_reduction}
for $\mathcal A$
with  Equation~\eqref{eq:Fedder_decomposition_general}, 
and then we apply  Lemma~\ref{lem:factor_out} to get 
that for every $w\in (R^{\fldK})_s$
\begin{align}\label{eq:Parseval_Frob_decomp}
\vol(\pi(w))
 &=
 \sum_{\lambda,e}\lambda
 \sum_{u\in\mathcal M_{s-d_e}}
 \bigl(
    Xu^p\circ
    \theta_1^{p-1}\cdots\theta_d^{p-1}e w
 \bigr)
 \vol(\pi(f_{\lambda,e}u))^p.
\end{align}
Terms with $f_{\lambda,e}=0$ are omitted.

Assume first that \textnormal{(b)} holds, and let
\[
    0\neq\alpha\in\mathcal A_{s_0}.
\]
Choose a homogeneous representative of $\alpha$ in
$(R^{\fldK})_{s_0}$, which we continue to denote by $\alpha$.
Applying Lemma~\ref{lem:factor_out} once more
to~\eqref{eq:Parseval_Frob_decomp}, with
\[
    w=\alpha^p\ell^{s-ps_0},
\]
gives
\begin{align}\label{eq:pAN_necessity_expansion}
\vol\bigl(\pi(\alpha^p\ell^{s-ps_0})\bigr)
 &=
 \sum_{\lambda,e}\lambda
 \sum_{u\in\mathcal M_{s-d_e-s_0}}
 c_{\lambda,e,u}\,
 \vol\bigl(\pi(\alpha f_{\lambda,e}u)\bigr)^p
\end{align}
for explicitly determined scalars
$c_{\lambda,e,u}\in\fldK$.

By~\eqref{eq:critical_degree_pAN}, the element
\[
    \pi(\alpha^p\ell^{s-ps_0})\in\mathcal A_s
\]
is nonzero.  Since
\[
    \vol:\mathcal A_s\longrightarrow\fldK
\]
is an isomorphism, the left-hand side
of~\eqref{eq:pAN_necessity_expansion} is nonzero.  Hence, for some
$\lambda,e,u$,
\[
    \vol\bigl(\pi(\alpha f_{\lambda,e}u)\bigr)\neq0.
\]

The element $f_{\lambda,e}u$ of $R$ is in  the ideal  
$\mathfrak J_F^R(I)$  and has degree 
\[
    d_e+(s-d_e-s_0)
      =s-s_0
      =s'.
\]
Thus no nonzero element of $\mathcal A_{s_0}$ annihilates
$(\overline{\mathfrak J_F})_{s'}$ under the perfect  Gorenstein 
pairing
\[
    \mathcal A_{s_0}\times\mathcal A_{s'}
      \longrightarrow
    \mathcal A_s
      \xrightarrow{\vol}
    \fldK.
\]
It follows that
\[
    (\overline{\mathfrak J_F})_{s'}
      =\mathcal A_{s'}.
\]
Therefore $R/I$ is $F$-wide with respect to
$(t_1,\ldots,t_d)$, proving \textnormal{(a)}.

Now assume \textnormal{(a)}.  Since $\mathcal A$ is standard graded,
the defining equality in degree $s'$ propagates to every larger
degree:
\begin{align}\label{eq:Fwide_propagates}
    (\overline{\mathfrak J_F})_q=\mathcal A_q
    \qquad(q\geq s').
\end{align}
Indeed,
\[
\mathcal A_q
  =\mathcal A_{s'}\mathcal A_{q-s'} 
  =(\overline{\mathfrak J_F})_{s'}
      \mathcal A_{q-s'}                       
  \subseteq(\overline{\mathfrak J_F})_q.
\]

We will show \textnormal{(c)} starting with the following special case:

\begin{claim}\label{claim:Fwide_small_power}
Let $0\leq k\leq p-1$ and let
$0\neq\alpha\in\mathcal A_j$.  If $pj+k\leq s$,
then
$\alpha^p\ell^k\neq0$.
\end{claim}

Choose a homogeneous representative of $\alpha$ in
$(R^{\fldK})_j$, which we again denote by $\alpha$.  Since $j\leq s_0$, 
we have $s-j\geq s-s_0=s'$. 
By~\eqref{eq:Fwide_propagates} and the perfect Gorenstein pairing,
there exists
\[
    h\in(\overline{\mathfrak J_F})_{s-j}
\]
such that
\[
    \vol(\alpha h)\neq0.
\]
Using~\eqref{eq:Fedder_root_generators} and expanding the
Frobenius coefficients (as in Subsection~\ref{subs!Frobeniusroots})  of $h$ into monomials, we can find
\[
    \lambda_*\in\Lambda,
    \qquad
    e_*\in E,
    \qquad
    z\in\mathcal M_{s-j-d_{e_*}}
\]
such that
\begin{align}\label{eq:chosen_nonzero_pairing}
    \vol\bigl(\pi(\alpha f_{\lambda_*,e_*}z)\bigr)\neq0.
\end{align}

Put $e'=\frac{X}{e_*}$.
This is a monomial because every exponent of $e_*$ lies between
$0$ and $p-1$.  
By the discussion of  Subsection~\ref{subsec:expansion}, using that $\mathcal A$ is Artinian we have
\[s = a(R/I) + T,\] 
where $a(R/I)$ is the $a$-invariant of $R/I$.

Homogeneity of~\eqref{eq:Fedder_decomposition_general} gives
\[
    p d_{e_*} + \deg (e_*) = (p-1)(n+a(R/I)) =(p-1)(n+s-T).
\]

Consequently,
\begin{align*}
\deg(e'z^p)
  &=(p-1)n-\deg e_*+p(s-j-d_{e_*}) \\
  &=(p-1)T+s-pj.
\end{align*}
Since $pj+k\leq s$, we can factor the monomial $e'z^p$ as
\begin{align}\label{eq:monomial_split}
    e'z^p=yw,
\end{align}
where
\[
    y\in\mathcal M_{(p-1)T+k},
    \qquad
    w\in\mathcal M_{s-pj-k}.
\]

We fix such a factorization and apply the differential
identity~\eqref{eq:differential_identity} to $\alpha^p w$.  Its
coefficients lie in $\fldK_0$, as required by
Remark~\ref{rem:differential_coefficients}.  Combining the
differential identity with
\eqref{eq:Fedder_decomposition_general} and
Lemma~\ref{lem:factor_out} yields
\begin{align}\label{eq:Fwide_differential_claim}
\partial_y
 \vol\bigl(\pi(\ell^k\alpha^p w)\bigr) 
 =(-1)^d k!
 \sum_{\lambda,e}\lambda
 \sum_{u\in\mathcal M_{s-d_e-j}}
 \bigl(Xu^p\circ eyw\bigr)
 \vol\bigl(\pi(\alpha f_{\lambda,e}u)\bigr)^p.
\end{align}

Let us determine which of the contractions
in~\eqref{eq:Fwide_differential_claim} are nonzero.  Since all
polynomials occurring in that contraction are monomials,
\eqref{eq:monomial_split} gives
\[
    Xu^p=e e'z^p.
\]
Since $X=e_*e'$, this is equivalent to
\[
    e_*u^p=ez^p.
\]
Comparing exponent vectors modulo $p$ shows that
$e=e_*$
because every exponent of both $e$ and $e_*$ lies between $0$ and
$p-1$.  The equality then gives $u=z$.  Therefore
\eqref{eq:Fwide_differential_claim} reduces to
\begin{align}\label{eq:nonperfect_non_cancel}
\partial_y
 \vol\bigl(\pi(\ell^k\alpha^p w)\bigr)
 &=
 (-1)^d k!
 \sum_{\lambda\in\Lambda}
 \lambda\,
 \vol\bigl(\pi(\alpha f_{\lambda,e_*}z)\bigr)^p.
\end{align}

We claim that this sum is nonzero.
The basis $\Lambda$ remains linearly independent over
\[
    \fldK^p=\fldk^p(\theta_{i,u}^p).
\]
Indeed, after clearing denominators, any relation over $\fldK^p$
becomes a polynomial relation in the algebraically independent
variables $\theta_{i,u}^p$, and comparison of coefficients gives a
relation over $\fldk^p$.

Every coefficient
$\vol\bigl(\pi(\alpha f_{\lambda,e_*}z)\bigr)^p$
in~\eqref{eq:nonperfect_non_cancel} belongs to $\fldK^p$, and the
coefficient corresponding to $\lambda_*$ is nonzero
by~\eqref{eq:chosen_nonzero_pairing}.  Hence the sum on the
right-hand side of~\eqref{eq:nonperfect_non_cancel} is nonzero.
Moreover, $k!\neq0$ because $0\leq k\leq p-1$.  Thus
\[
    \partial_y
    \vol\bigl(\pi(\ell^k\alpha^p w)\bigr)\neq0.
\]
In particular, $\vol\bigl(\pi(\ell^k\alpha^p w)\bigr)\neq0$,
and thus, 

$
    \pi(\ell^k\alpha^p)\neq0,
$
which proves Claim~\ref{claim:Fwide_small_power}.

It remains to prove \textnormal{(c)}.  Suppose, to the contrary, that
there exist
\[
    0\neq\alpha\in\mathcal A_j,
    \qquad
    j\leq\left\lfloor\frac{s}{p}\right\rfloor,
\]
such that
\[
    \alpha^p\ell^{s-pj}=0.
\]
Let $t$ be the smallest nonnegative integer such that
\[
    \alpha^p\ell^t=0.
\]
Note that $t\geq p$ by Claim~\ref{claim:Fwide_small_power}. Write
\[
    t=pq+r,
    \qquad
    0\leq r\leq p-1.
\]

 We set $\beta=\alpha\ell^q$.
 Because $q< t$, we have $\alpha^p\ell^q\neq 0$. Hence, $\beta \neq 0$. Since $t\leq s-pj$, it follows that
\[
    p\deg\beta+r
      =p(j+q)+r
      =pj+t
      \leq s.
\]
Claim~\ref{claim:Fwide_small_power}, applied to $\beta$ and $r$, gives
\[
    0\neq\beta^p\ell^r
      =\alpha^p\ell^{pq+r}
      =\alpha^p\ell^t,
\]
which is a contradiction.  Therefore
\[
    \alpha^p\ell^{s-pj}\neq0
\]
for every nonzero $\alpha\in\mathcal A_j$ and every
$j\leq\lfloor s/p\rfloor$.  Thus $(\mathcal A,\ell)$ satisfies
$p$-AN, proving \textnormal{(c)}. 
\end{proof}

\subsection{Lefschetz consequences in positive characteristic} \label{subs!lefschetzconsequences}
The following elementary argument supplies the Lefschetz conclusion advertised in the introduction. 
We keep using the notations of the previous 
subsection. In particular,  $I$
is a homogeneous ideal of $R$ with $R/I$ Gorenstein of positive Krull dimension.

\begin{corollary}[$F$-wide implies SLP in characteristic $2$]\label{cor:Fwide_SLP}
Assume $p=2$ and $R/I$ is $F$-wide with respect to a degree sequence.
Let $\mathcal A$ be the generic Artinian reduction  of $R/I$
with respect to the same degree sequence. Then $\mathcal A$
has the Strong Lefschetz Property
with strong Lefschetz element equal to the generic linear form $\ell$.
\end{corollary}

\begin{proof}
By Theorem~\ref{thm:Fwide_equiv}, $(\mathcal A,\ell)$ satisfies $2$-AN. 
Let $s$ be the socle degree and let $i\leq\lfloor s/2\rfloor$. If
\[
    \ell^{s-2i}\alpha=0
    \qquad(\alpha\in\mathcal A_i),
\]
then
\[
    \alpha^2\ell^{s-2i}=0.
\]
By $2$-AN, this forces $\alpha=0$. Hence
\[
    \ell^{s-2i}\colon\mathcal A_i\longrightarrow\mathcal A_{s-i}
\]
is injective, and it is an isomorphism by  Gorenstein duality.

It is well-known, see for example \cite[p.~104]{Hetal}, that  the Strong Lefschetz Property follows.
\end{proof}

Let us note that a weaker statement can be recovered in every positive characteristic. For analogous results see 
\cite{KLS}.

\begin{corollary}\label{cor:Fwide_SLPpos} 
Assume $p>0$ and  $R/I$ is $F$-wide with respect to a degree sequence.
Let $\mathcal A$ be the generic Artinian reduction  of $R/I$
with respect to the same degree sequence and $s$ be
the socle degree of $\mathcal A$.  Then, the two multiplication maps  
\[
    \ell^{s-pi}\colon\mathcal A_i\longrightarrow\mathcal A_{s-(p-1)i}
\]
and
\[\ell\colon \mathcal A_i\longrightarrow\mathcal A_{i+1}\]
are injective for $i< s/p$, where $\ell$ is the generic linear form.
\end{corollary}

\begin{proof}
By Theorem~\ref{thm:Fwide_equiv}, $(\mathcal A,\ell)$ satisfies $p$-AN. Let $\alpha\in \mathcal A_i$ for $i<s/p$ satisfy $\ell^{s-pi}\alpha=0$. Then $p$-anisotropy implies  $\alpha=0$. Hence, multiplication by $\ell^{s-pi}$ is injective. Because $s-pi\geq 1$, injectivity of multiplication by $\ell$ is an immediate consequence.
\end{proof}

\begin{remark}
\label{rem:reduction_to_characteristic_zero}

For a suitable flat family over an integral \(\mathbb Z\)-algebra, a Lefschetz property in characteristic \(2\) implies the corresponding property in characteristic \(0\).

Let $\Lambda$ be an integral finitely generated $\mathbb{Z}$-algebra of
characteristic zero, and let $S$ be a finitely presented standard graded
$\Lambda$-algebra that is flat over $\Lambda$.
Fix a positive degree sequence $(t_1,\ldots,t_d)$, homogeneous elements
$\theta_i\in S_{t_i}$, and a linear form $\ell\in S_1$.
Suppose that there exists a prime ideal $\mathfrak p\subset\Lambda$
containing $2$ such that the following holds: $S\otimes_\Lambda\kappa(\mathfrak p)$ is Cohen--Macaulay of dimension $d$; the images of $\theta_1,\ldots,\theta_d$
form a homogeneous system of parameters for
$S\otimes_\Lambda\kappa(\mathfrak p)$; and the resulting Artinian
reduction has the WLP, respectively SLP, with Lefschetz element given
by the image of $\ell$.
We claim that the corresponding Artinian reduction over
$\operatorname{Frac}(\Lambda)$ has the same Lefschetz property.

To see this, replace $\Lambda$ by the local ring
$B=\Lambda_{\mathfrak p}$.
Since $S\otimes_\Lambda B$ is flat over $B$, its graded pieces are finite flat
$B$-modules, hence free.
The images of $\theta_1,\ldots,\theta_d$ form a regular sequence on
the special fiber, by the Cohen--Macaulay assumption.
It follows inductively that the graded pieces of
\[
  C=(S\otimes_\Lambda B)/(\theta_1,\ldots,\theta_d)
\]
are finite free $B$-modules.
Indeed, multiplication by each $\theta_j$, on $(S\otimes_\Lambda B)/(\theta_1,\ldots,\theta_{j-1})$, is a map between finite free $B$-modules whose
reduction modulo the maximal ideal is injective. Hence, the matrix representing this map has a maximal minor which is a unit in \(B\). Thus the map is split injective, and its cokernel is free. Since the special fiber of $C$ is Artinian, Nakayama's lemma 
shows that the sufficiently high graded pieces of  $C$ vanish.

Thus the multiplication maps
\[
  \times\ell^q\colon C_i\longrightarrow C_{i+q}
\]
are represented by matrices between finite free $B$-modules whose reductions modulo the maximal ideal have
maximal rank for all $(i,q)$ required by the relevant Lefschetz
property.
Consequently, each matrix has a maximal minor which is a unit in $B$.
These multiplication maps therefore retain maximal rank over
$\operatorname{Frac}(B)=\operatorname{Frac}(\Lambda)$, proving the claim.

For the generic Artinian reduction, we may take
\[
  \Lambda=\mathbb{Z}[\theta_{i,u}],
  \qquad \mathfrak p=(2),
\]
where the variables include the coefficients of the generic Lefschetz
element.
The residue field is then $\mathbb{F}_2(\theta_{i,u})$, while the
fraction field has characteristic zero.
\end{remark}

\section{Applications to \texorpdfstring{$F$}{F}-pure families}
\label{sec:Fpure_applications}

Throughout this section, $\fldk$ is a perfect field of characteristic $2$.
The perfectness assumption is convenient for the standard formulations of the
$F$-purity results quoted below; 
the Lefschetz property we use was established in Corollary~\ref{cor:Fwide_SLP} for all characteristic~$2$ fields.

\begin{remark} The perfectness assumption of $\fldk$ is essentially no loss of generality. Indeed, 
assume $\fldk$ is non-perfect and 
we are given an algebra $S$, a system of parameters $\theta_1,\dots,\theta_d$, and a linear element $\ell$ over  $\fldk$. Then a Lefschetz property of $\ell$ for the Artinian reduction $(S\otimes_{\fldk} \overline{\fldk})/(\theta_1,\dots,\theta_d)$ implies the same Lefschetz property of $\ell$ for the Artinian reduction $S/(\theta_1,\dots,\theta_d)$. Note also that $S$ is F-pure if and only if $S \otimes_\fldk \bar{\fldk}$ is F-pure, by Proposition  \ref{prop:Fedder_criterion}, since $(I^{[p]} : I)$ and $\mathfrak{m}^{[p]}$ are preserved under the faithfully flat extension  $\fldk[x_1, \dots, x_n] \to \bar{\fldk}[x_1, \dots, x_n]$.
\end{remark}

To prove Lefschetz properties we have to check two different conditions.  The first is
$F$-purity, which implies $F$-wideness.  The second is Gorensteinness, which
supplies the perfect pairing used in the Lefschetz argument.   Some of the
families below are Gorenstein by construction.  In the other families,
Gorensteinness is an additional numerical, combinatorial, or geometric
condition.

Let $S$ be a standard graded Cohen--Macaulay algebra of dimension $d\geq 1$, and let
\[
    \mathbf t=(t_1,\ldots,t_d)
\]
be a sequence of positive integers.  We write
$\mathcal A_{\mathbf t}(S)$ for the generic Artinian reduction of $S$ by
parameters of degrees $t_1,\ldots,t_d$, and we take the Lefschetz element to be
the generic linear form.

For each of the applications we will use the following corollary.

\begin{corollary}\label{cor:Fpure_families}
Let $S$ be a standard graded Gorenstein $F$-pure algebra over $\fldk$.  Then,
for every positive degree sequence $\mathbf t$, the generic Artinian reduction
$\mathcal A_{\mathbf t}(S)$ has the Strong Lefschetz Property.
\end{corollary}

\begin{proof}
By Proposition~\ref{prop!everyFpureisFwide}, the algebra $S$ is $F$-wide with respect
to every degree sequence.  Corollary~\ref{cor:Fwide_SLP} then gives the Strong
Lefschetz Property for $\mathcal A_{\mathbf t}(S)$.
\end{proof}

\subsection{Complete intersections}

Complete intersections are Gorenstein, so in this class only $F$-purity has
to be checked.  In characteristic $2$,
Proposition~\ref{prop:Fedder_complete_intersection} gives a concrete
criterion.

\begin{corollary}[Complete intersections \cite{AOPP}]
\label{cor:applications_complete_intersections}
Let
\[
    S=R/(f_1,\ldots,f_c),
\]
where $f_1,\ldots,f_c$ is a homogeneous regular sequence, and put
$g=f_1\cdots f_c$.  Assume that $g$ contains a squarefree monomial with
nonzero coefficient.  Then $S$ is $F$-pure, and
$\mathcal A_{\mathbf t}(S)$ has the Strong Lefschetz Property for every
positive degree sequence $\mathbf t$.
\end{corollary}

\begin{proof}
The quotient $S$ is Gorenstein.  By
Proposition~\ref{prop:Fedder_complete_intersection}, the squarefree monomial
condition is equivalent to $F$-purity in characteristic $2$.  The result follows from
Corollary~\ref{cor:Fpure_families}.
\end{proof}

\begin{remark}
Assume $f \in R$ is a nonzero homogeneous element
of positive degree $q$. We set 
$S=R/(f)$. 
By Proposition~\ref{prop:Fwide_hypersurfacepart2} we get that $S$ is $F$-wide for the linear degree sequence, 
hence  Corollary~\ref{cor:Fwide_SLP} implies that the
generic linear  Artinian reduction of $S$ has the SLP. (An alternative argument is to eliminate, using the
linear system of parameters,  all except one of the variables.)  Assume now 
that $S$ is $F$-pure, which by 
Proposition~\ref{prop:Fedder_complete_intersection}
is equivalent 
to $f$ containing
a squarefree monomial with nonzero coefficient. Then, 
Corollary~\ref{cor:applications_complete_intersections} implies that the generic Artinian reduction of $S$ with respect to any positive degree sequence  has the SLP. 
\end{remark}

\subsection{Pfaffian and determinantal rings}

Write $\fldk[M]$ for the polynomial ring in the distinct indeterminates of a
matrix $M$, and $I_r(M)$ for the ideal of its $r\times r$ minors.  In
Table~\ref{tab:matrix_families}, $Z$, $X$, and $Y$ are respectively generic
alternating, generic rectangular, and generic symmetric matrices.  The ideal
$\operatorname{Pf}_{2r}(Z)$ is generated by the Pfaffians of size $2r$.
The $r\times n$ Hankel matrix is $H=(x_{i+j-1})$, so
$\fldk[H]=\fldk[x_1,\ldots,x_{r+n-1}]$.

\begin{corollary}[Pfaffian and determinantal rings]
\label{cor:applications_matrix_rings}
\label{cor:applications_Pfaffian}
\label{cor:applications_generic_determinantal}
\label{cor:applications_symmetric_determinantal}
\label{cor:applications_Hankel}
\label{cor:applications_ladder}
For every ring $S$ in Table~\ref{tab:matrix_families} satisfying the stated
Gorenstein condition, $\mathcal A_{\mathbf t}(S)$ has the Strong Lefschetz
Property for every positive degree sequence $\mathbf t$.
\end{corollary}

\begin{proof}
The cited results give $F$-purity throughout the indicated ranges,
via strong $F$-regularity in the first two rows.
Corollary~\ref{cor:Fpure_families} applies under the Gorenstein condition
in the last column.
\end{proof}

\begin{table}[htbp]
\centering
\caption{Matrix rings to which Corollary~\ref{cor:Fpure_families} applies.}
\label{tab:matrix_families}
\small
\renewcommand{\arraystretch}{1.2}
\begin{tabular}{@{}p{.35\linewidth}@{\hspace{.025\linewidth}}p{.255\linewidth}@{\hspace{.025\linewidth}}p{.345\linewidth}@{}}
\hline
\raggedright\bfseries Ring and range &
\raggedright\bfseries Source of $F$-purity &
\raggedright\bfseries Gorenstein condition \tabularnewline
\hline
\raggedright Alternating $n\times n$, $\fldk[Z]/\operatorname{Pf}_{2r}(Z)$,
$2\le r\le\lfloor n/2\rfloor$ &
\raggedright \cite{Baetica2001} &
\raggedright All such $n,r$ \cite[Introduction]{Fong2026}. \tabularnewline[3pt]
\raggedright Generic $m\times n$, $\fldk[X]/I_r(X)$,
$2\le r\le\min(m,n)$ &
\raggedright \cite[Thm.~7.14]{HochsterHuneke1994} &
\raggedright $m=n$ \cite{BrunsVetter1988}. \tabularnewline[3pt]
\raggedright Symmetric $n\times n$, $\fldk[Y]/I_r(Y)$, $2\le r\le n$ &
\raggedright \cite[Prop.~2.2]{Fong2026} &
\raggedright $n\equiv r\pmod 2$ \cite{Goto1979,Fong2026}. \tabularnewline[3pt]
\raggedright Hankel $r\times n$, $\fldk[H]/I_r(H)$, $2\le r\le n$ &
\raggedright \cite[Thm.~4.1]{ConcaEtAl2018} &
\raggedright $r=n$ \cite[\S1]{ConcaEtAl2018}. Here $I_n(H)=(\det H)$. \tabularnewline[3pt]
\raggedright Standard graded mixed two-sided ladder rings covered by
the cited result &
\raggedright \cite[Cor.~5.4]{DeStefaniEtAl2026} &
\raggedright Assume $S$ is Gorenstein. \tabularnewline
\hline
\end{tabular}
\end{table}

The first four families consist of domains.  For the Pfaffian, generic and
symmetric cases, see \cite[Sections~7C, 7A and 7B]{ConcaWelker}, respectively,
and also \cite[Theorem~1.10]{BrunsConca} for the generic case.
For unmixed two-sided ladders, \cite{Conca1996} characterizes Gorensteinness
in terms of the ladder shape.  For mixed two-sided ladders,
\cite{Gorla2007} gives a criterion under the hypotheses of that paper.

\subsection{Stanley--Reisner and semigroup-type rings}

\subsubsection{Stanley--Reisner rings}
Let $\Delta$ be a finite simplicial complex and write $\fldk[\Delta]$ for
its Stanley--Reisner ring.  Such rings are $F$-pure in every positive
characteristic \cite[Proposition~5.38]{HochsterRoberts1976}.

\subsubsection{Normal affine semigroup rings}

Normal affine semigroup
rings are $F$-pure in every positive characteristic
\cite[Corollary~6.3]{BrunsLiRomer2006}. Let $M$ be a positive normal affine monoid, let
\[
    C=\mathbb R_{\geq0}M,
\]
and assume that $\fldk[M]$ is standard graded.    By the Danilov--Stanley
description of the canonical module, $\fldk[M]$ is Gorenstein if and only
if there exists $\gamma\in M$ such that
\begin{align}\label{eq:Gorenstein_semigroup_criterion}
    \operatorname{relint}(C)\cap  M=\gamma+M;
\end{align}
see \cite[Section~6.3]{BH}.

\begin{corollary}[Normal affine semigroup rings]
\label{cor:applications_semigroup}
Let $M$ be as above and assume that
\eqref{eq:Gorenstein_semigroup_criterion} holds.  Then
$\mathcal A_{\mathbf t}(\fldk[M])$ has the Strong Lefschetz Property for
every positive degree sequence $\mathbf t$.
\end{corollary}

\begin{proof}
The existence of $\gamma$ as above is equivalent to Gorensteinness while $F$-purity is a consequence of normality. The conclusion follows from Corollary~\ref{cor:Fpure_families}.
\end{proof}

An example of a normal affine semigroup ring is the Ehrhart ring  $\fldk[P]$ of a lattice polytope $P$.

\subsubsection{Seminormal semigroup rings and toric face rings}

Seminormal semigroup rings and toric face rings are $F$-pure only under additional conditions.

\begin{corollary}[Seminormal semigroup rings and toric face rings]
\label{cor:applications_toric_face}
Let $S$ be one of the following $\fldk$-algebras:
\begin{compactitem}
\item $S=\fldk[M]$ for a seminormal affine semigroup $M$ satisfying the
$F$-purity criterion of \cite[Proposition~6.2]{BrunsLiRomer2006};
\item $S=\fldk[\mathcal M]$ for a monoidal complex $\mathcal M$ satisfying
the $F$-purity criterion of \cite[Theorem~6.3]{Nguyen2012}.
\end{compactitem}
Suppose that $S$ is standard graded and Gorenstein. Then $\mathcal A_{\mathbf t}(S)$ has the Strong Lefschetz Property for
every positive degree sequence $\mathbf t$.
\end{corollary}

\begin{proof}
In either case, we have $F$-purity by assumption.  The conclusion
follows from Corollary~\ref{cor:Fpure_families}.
\end{proof}

\subsection{Section rings of Frobenius-split varieties}

Let $X$ be a projective Cohen--Macaulay scheme over $\fldk$ of positive dimension, let
$\mathcal L$ be an ample invertible sheaf, and write
\[
    S(X,\mathcal L)
       =\bigoplus_{m\geq0}H^0(X,\mathcal L^{\otimes m})
\]
for the corresponding section ring.

\begin{prop}
\label{prop:applications_subcanonical_section_ring}
Assume that:
\begin{compactitem}
\item $X$ is Frobenius split;
\item $S=S(X,\mathcal L)$ is standard graded and Cohen--Macaulay; and
\item there is an integer $a$ such that
\[
    \omega_X\cong\mathcal L^{\otimes a}.
\]
\end{compactitem}
Then $S$ is Gorenstein and $F$-pure.  Consequently,
$\mathcal A_{\mathbf t}(S)$ has the Strong Lefschetz Property for every
positive degree sequence $\mathbf t$.
\end{prop}

\begin{proof}
Frobenius splitting of $X$ implies that its section ring is $F$-pure; see
\cite[Theorem~2.15]{SmithZhang2015}.  Since $S$ is Cohen--Macaulay, the
canonical module of the section ring is
\[
    \omega_S
      \cong
    \bigoplus_{m\in\mathbb Z}
      H^0\bigl(X,\omega_X\otimes\mathcal L^{\otimes m}\bigr)
\]
with its natural grading; see \cite[Section~3.6]{BH}.  
Because $\omega_X\cong\mathcal L^{\otimes a}$, we have $\omega_S\cong S(a)$, and so $S$ is Gorenstein. 
Corollary~\ref{cor:Fpure_families} now applies.
\end{proof}

Recall that an invertible sheaf $\mathcal L$ is said to be {\em normally generated} when the section ring $S(X,\mathcal L)$ is standard graded. For cohomological criteria of normal generation and Cohen-Macaulayness of section rings see \cite[Section~1.8]{Lazarsfeld} and  \cite[Chapter~3]{Kollar:singularities} respectively.

\begin{corollary}[Flag and Schubert varieties]
\label{cor:applications_flag_Schubert}
Let $X$ be a flag or Schubert variety covered by
\cite{MehtaRamanathan1985}, and let $\mathcal L$ be a normally generated ample invertible
sheaf.  Assume that $S(X,\mathcal L)$ is Cohen--Macaulay and that 
$\omega_X\cong\mathcal L^{\otimes a}$ for some $a\in\mathbb Z$.  Then every
generic Artinian reduction of $S(X,\mathcal L)$ has the Strong
Lefschetz Property.
\end{corollary}

\begin{proof}
The cited result implies Frobenius splitting.  The result follows from
Proposition~\ref{prop:applications_subcanonical_section_ring}.
\end{proof}

\begin{remark}
For flag and Schubert varieties, Frobenius splitting and Gorensteinness are
separate issues.  The first is supplied uniformly by Frobenius-splitting
theory, whereas the second depends on the chosen variety and embedding.
\end{remark}

\begin{corollary}[Ordinary elliptic curves]
\label{cor:applications_ordinary_elliptic}
Let $E$ be an ordinary elliptic curve over $\fldk$, and let $\mathcal L$ be
an ample invertible sheaf of degree at least $3$.
Then every generic  Artinian reduction of $S(E,\mathcal L)$ has
the Strong Lefschetz Property.
\end{corollary}

\begin{proof}
The degree condition on $\mathcal L$ implies normal generation.
The curve $E$ is Frobenius split by \cite[Lemma~1.1]{MehtaSrinivas1987}.  Its section
ring is a two-dimensional normal Cohen--Macaulay domain, and
$\omega_E\cong\mathcal O_E=\mathcal L^{\otimes0}$. The conclusion follows from
Proposition~\ref{prop:applications_subcanonical_section_ring}.
\end{proof}

\section{Gorenstein domains without generic WLP}\label{sec:domains_without_WLP}

We now prove Theorem~\ref{thm:intro_counterexample}.  It is an immediate corollary of the next theorem.

\begin{theorem}\label{thm:domain_counterexample}
Let $p$ be a prime and let $\fldk$ be a field of characteristic $p$. For every integer
\[
    m>\frac{2p}{p-1},
\]
and in particular for every $m\geq5$, the standard graded algebra
\[
    B_m
      =\fldk[x,y_1,\ldots,y_m,z_1,\ldots,z_m]
       /(y_i^p-x^{p-1}z_i:1\leq i\leq m)
\]
is a complete intersection domain such that every linear Artinian reduction fails to have the Weak Lefschetz Property.
\end{theorem}

\begin{proof}
It is well-known that due to semicontinuity it is enough to prove the statement for the generic Artinian reduction. Write $R=\fldk[x,y_1,\ldots,y_m,z_1,\ldots,z_m]$ and
$I=(g_1,\ldots,g_m)$, where $g_i=y_i^p-x^{p-1}z_i$.
Each $g_i$ is monic in the new variable $y_i$ after adjoining
$y_1,\ldots,y_{i-1}$ to $\fldk[x,z_1,\ldots,z_m]$ and imposing the preceding
relations. Thus $g_1,\ldots,g_m$ form a regular sequence, and $B_m=R/I$
is free over $\fldk[x,z_1,\ldots,z_m]$ with basis the monomials
$y_1^{b_1}\cdots y_m^{b_m}$ with $0\leq b_i<p$. In particular, $x$ is a
nonzerodivisor. By inverting  $x$ we obtain $B_m[x^{-1}]=\fldk[x^{\pm1},y_1,\ldots,y_m]$. Hence $B_m$ is a
complete-intersection domain of dimension $m+1$, and thus is Gorenstein.

Over the generic coefficient field $\fldK$, take a generic linear system of
parameters $\Theta=(\theta_1,\ldots,\theta_{m+1})$ and the generic linear
form $\ell$. Write $\pi:R^{\fldK}\twoheadrightarrow S=R^{\fldK}/(\Theta)$
and $\mathcal A=S/\pi(I R^{\fldK})$. The images of $x$ and $\ell$ are
linearly independent over $\fldK$. Extend them to a basis of $S_1$ and put
\[
    S=\fldK[x,\ell,w_1,\ldots,w_{m-2}],\qquad
    \mathfrak q=(x^{p-1},\ell,w_1^p,\ldots,w_{m-2}^p).
\]
The $p$-th power of every linear form lies in
$(x^p,\ell^p,w_1^p,\ldots,w_{m-2}^p)$. Applying this to $\pi(y_i)$ gives
\begin{align}\label{eq:domain_ideal_containment}
    \pi(I R^{\fldK})+(\ell)\subset\mathfrak q.
\end{align}
The monomial $x^{p-2}w_1^{p-1}\cdots w_{m-2}^{p-1}$ is nonzero in
$S/\mathfrak q$ in degree $D=(p-2)+(m-2)(p-1)=m(p-1)-p$.
By~\eqref{eq:domain_ideal_containment}, $\mathcal A/(\ell)$ surjects onto
$S/\mathfrak q$, so the cokernel of
$\ell:\mathcal A_{D-1}\to\mathcal A_D$ is nonzero.

As an Artinian complete intersection of $m$ forms of degree $p$, $\mathcal A$
has Hilbert series $(1+t+\cdots+t^{p-1})^m$ and socle degree $s=m(p-1)$.
Its Hilbert function is symmetric and unimodal. The hypothesis on $m$ gives
$D=s-p>s/2$, so $\dim_{\fldK}\mathcal A_{D-1}\geq\dim_{\fldK}\mathcal A_D$.
Maximal rank would require surjectivity in degree $D$. Thus $\mathcal A$
fails WLP.
\end{proof}

When $p=2$, Corollary~\ref{cor:Fwide_SLP} shows that the rings in Theorem~\ref{thm:domain_counterexample} are not $F$-wide for the linear degree sequence. For $p>2$, the failure of the WLP alone does not imply the failure of $F$-wideness by the results proven here. We do have the following characterization of $F$-wideness for $B_m$ for the linear degree sequence.

\begin{prop} \label{prop!nonFwideRemark} The standard graded algebra $B_m$ is $F$-wide for the linear degree sequence if and only if $m<2p/(p-1)$.  
\end{prop}

\begin{proof}
First suppose $m<2p/(p-1)$. 
By Proposition~\ref{prop:Fedder_complete_intersection} and \eqref{eq:Fedder_root_polynomial}, 
the Fedder root ideal of $I$ is
\[
\mathfrak J_F^R(I)=I+
\left(\prod_{i=1}^m(y_i^p-x^{p-1}z_i)^{p-1}\right)^{[1/p]}.
\]
Set $Y=\prod_{i=1}^m y_i$. Then
\[
\prod_{i=1}^m(y_i^p-x^{p-1}z_i)^{p-1}
\equiv
(Y^{p-1})^p+
\sum_{i=1}^m
\left(\frac{Y^{p-1}}{y_i}\right)^p x^{p-1}z_i
\pmod{x^p},
\]
since $2(p-1)\geq p$. As the monomials $x^{p-1}z_i$ correspond to distinct elements of a basis of $R$ over $R^p$, we get
\[
 \mathfrak J_F^R(I)
+(x)
=
\left(x,y_1^p,\ldots,y_m^p,
\frac{Y^{p-1}}{y_1},\ldots,\frac{Y^{p-1}}{y_m}\right).
\]
Since $s<2p$, we have
\[
s'=s-\left\lfloor\frac{s}{p}\right\rfloor\geq s-1.
\]
To prove $F$-wideness, it suffices to show that the image of $ \mathfrak J_F^R(I)$ in $\mathcal A$ contains $\mathcal A_{s-1}$. By semicontinuity, it suffices to show that the image of  $\mathfrak J_F^R(I)$ in  $A$ contains $A_{s-1}$ for the Artinian reduction
\[
A=B_m/(\Theta')
=\fldk[y_1,\ldots,y_m]/(y_1^p,\ldots,y_m^p)
\]
by  the  linear system of parameters
$\Theta'=(x,z_1,\ldots,z_m)$.
The monomials $Y^{p-1}/y_i$ for $1\leq i\leq m$ form a
basis of $A_{s-1}$. Consequently,
\[
\left(R/(\mathfrak J_F^R(I)+(\Theta'))\right)_{s-1}=0.
\]

For $m\geq 2p/(p-1)$, we will show that $B_m$ does not satisfy $p$-anisotropy for a generic linear form and is therefore not $F$-wide by Theorem~\ref{thm:Fwide_equiv}. Let $\mathcal A$ be the generic linear reduction of $B_m$.
Since $y_1,\dots,y_m$ is a vector space basis for $\mathcal A_1$, we can write 
\[x=\sum_{j=1}^m a_j y_j,\quad z_i=\sum_{j=1}^m b_{ij}y_j.\]
Observe that $a_i,b_{ij}$ are algebraically independent over $k$ by the choice of the generic linear ideal.
Set $h=x-\sum_{i=1}^m a_i^pz_i$. We claim that for some $i$, $hy_i\neq 0$, but $(hy_i)^p=0$, producing a nonzero element of degree $2\leq\lfloor s/p\rfloor$ with vanishing $p$th power. This violates $p$-anisotropy.  
If $hy_i=0$ for all $i$, then $h$ is a degree $1$ socle element, hence equal to $0$. This implies the disallowed algebraic relation $a_j-\sum_{i=1}^m a_i^pb_{ij}=0$ for any $j$.
Now, for any $i$,
\[(hy_i)^p=h^py_i^p=h^{p-1}z_i(hx^{p-1})=h^{p-1}z_i(x^p-\sum_{j=1}^m a_j^px^{p-1}z_j)=h^{p-1}z_i(x^p-\sum_{j=1}^m a_j^py_j^p)=0.\]
Therefore, $B_m$ is not $F$-wide.
\end{proof}

\end{document}